\documentclass[12 pt,reqno]{amsart}

\usepackage{latexsym, amsmath, bm, amssymb, longtable, booktabs,amscd,microtype,booktabs,cases}
\usepackage[square,numbers]{natbib}
\usepackage{graphicx}
\usepackage[dvipsnames]{xcolor}
\usepackage{caption}
\usepackage{dsfont}
\usepackage[all]{xy}
\usepackage{enumerate}

\usepackage{multirow}
\usepackage{tikz}
\usetikzlibrary{matrix,arrows,decorations.pathmorphing}
\usepackage{collectbox}
\usepackage{enumerate}
\usepackage[colorinlistoftodos,prependcaption, textsize=tiny]{todonotes}
\reversemarginpar
\usepackage{amsmath}
\usepackage{enumitem}
\usepackage{hyperref}
\let\oldtocsection=\tocsection

\let\oldtocsubsection=\tocsubsection

\let\oldtocsubsubsection=\tocsubsubsection

\renewcommand{\tocsection}[2]{\hspace{0em}{\vspace{0.5em}}\oldtocsection{#1}{#2}}
\renewcommand{\tocsubsection}[2]{\hspace{1em}{\vspace{0.5em}}\oldtocsubsection{#1}{#2}}
\renewcommand{\tocsubsubsection}[2]{\hspace{2em}\oldtocsubsubsection{#1}{#2}}
\hypersetup{
	colorlinks,
	citecolor=red,
	filecolor=black,
	linkcolor=blue,
	urlcolor=black
}

\numberwithin{equation}{section} 
\newcommand{\complex}{\mathbb{C}}
\newcommand{{\mg}}{\mathfrak{g}}
\newcommand{{\vaccum}}{|0 \rangle}
\newcommand{{\fin}}{\bar{\mathfrak{g}}}
\newcommand{{\aff}}{\mathfrak{g}}
\newcommand{{\haff}}{\hat{\mathfrak{g}}}

\newcommand{\mh}{\mathfrak{h}}

\newcommand{\ha}{\hat{\mathfrak{a}}}
\newcommand{\hb}{\hat{\mathfrak{b}}}

\newcommand{\integers}{\mathbb{Z}}
\newcommand{\gtts}{\mathcal{T}(\sigma)}

\makeatother

\newtheorem{thm}{Theorem}[section]
\newtheorem{theorem}[thm]{Theorem}

\newtheorem{prop}[thm]{Proposition}

\theoremstyle{definition}
\newtheorem{definition}[thm]{Definition}
\newtheorem{remark}[thm]{Remark}

\theoremstyle{definition}

\theoremstyle{remark}

\theoremstyle{remark}

\makeatletter
\def\imod#1{\allowbreak\mkern10mu({\operator@font mod}\,\,#1)}
\makeatother
\begin{document}
	
\title{Representations of Twisted toroidal Lie algebras and generalised Virasoro twisted toroidal Lie algebras}
\author{Laboni Pal, and Sachin S. Sharma }
\date{}

\maketitle
\begin{abstract} We construct representations of twisted toroidal and
generalised Virasoro twisted toroidal Lie algebras from
twisted affine modules of nonzero level, hyperbolic lattice
modules, and the affine Lie algebra
\(\widehat{\mathfrak{gl}}_n\) modules.
Our main emphasis is on integrable representations.
For integrable highest weight affine input, we obtain
irreducible integrable modules for the generalised Virasoro
twisted toroidal algebra with finite-dimensional weight
spaces. We establish their generalised highest weight
structure, relate lattice-coset components by explicit
automorphisms, and identify the family with nonzero affine
central charge and vanishing remaining central charges
with the corresponding classified modules in \cite{FJS, JiangMeng}. Under suitable
level and degree-normalisation conditions, we extend the
action to a Virasoro algebra and determine its central charge.     
\end{abstract}

{\bf{Notations:}}
Throughout this paper, we use the following conventions:
\begin{itemize}
    \item
    \(\mathbb C\), \(\mathbb Z\), \(\mathbb Z_{\geq0}\), and
    \(\mathbb Z_{>0}\) denote the complex numbers, integers,
    nonnegative integers, and positive integers, respectively.
    All vector spaces, Lie algebras, and tensor products are
    over \(\mathbb C\), unless stated otherwise.

    \item
    The integer \(r\) denotes the order of the diagram
    automorphism \(\sigma\), and \(n\) denotes the number of
    spatial variables. We call \(t_0\) the \emph{affine loop
    variable} and \(t_1,\ldots,t_n\) the \emph{spatial
    coordinates}.

    \item
    For \(m=(m_1,\ldots,m_n)\in\mathbb Z^n\), we write
    \[
    t^m=t_1^{m_1}\cdots t_n^{m_n},
    \qquad
    d_i=t_i\frac{\partial}{\partial t_i}
    \quad(0\leq i\leq n).
    \]
    For $(s_0,m_1,\ldots,m_n) \in \mathbb{Z}^{n+1}$, we write
    $$t_0^{s_0}t^{m} = t_0^{s_0}t_1^{m_1}\cdots t_n^{m_n}.$$

    \item
    We denote the universal enveloping algebra of a Lie
    algebra \(L\) by \(U(L)\), and the symmetric algebra
    of a vector space \(E\) by \(S(E)\).
\end{itemize}

\section{Introduction}

In the representation theory of infinite-dimensional Lie algebras,
affine Kac--Moody algebras and the Virasoro algebra take centre stage.
They have a wide range of applications in mathematics and mathematical
physics. Their remarkable success has inspired mathematicians to
generalise these notions. Toroidal Lie algebras and Witt algebras are
natural generalisations of affine Kac--Moody algebras and the Virasoro
algebra, respectively. Unlike affine Kac--Moody algebras, toroidal
current algebras have infinite-dimensional centres, which makes their
representation theory more challenging.

Vertex algebras were introduced by R.~Borcherds in connection with
the Monster group's action on the Frenkel--Lepowsky--Meurman moonshine
module \(V^{\natural}\) \cite{REB}. They subsequently became a crucial
ingredient in his celebrated proof of the monstrous moonshine
conjecture \cite{REB1}. Toroidal Lie algebras (TLAs, in short) and
vertex algebras are closely related, as vertex operators provide
an effective method for constructing large classes of toroidal
representations. These constructions have been studied extensively
\cite{MR1,FEBZ,FILM,K1,KRR,HL1,MRY}. In particular, Rao and Moody
constructed a large class of integrable modules for toroidal Lie
algebras \cite{MR1}. For full toroidal Lie algebras (FTLAs, in short),
Billig classified the simple objects in a category of bounded
modules \cite{YULYB}.

Twisted vertex operators incorporate finite-order automorphisms into
vertex-operator constructions. Their study led to the notion of
twisted modules over vertex algebras, in which the action is described
by fields whose fractional modes are determined by the automorphism.
These modules provide a natural framework for studying representations
of twisted affine and twisted toroidal Lie algebras.

Twisted toroidal Lie algebras (TTLAs, in short) are natural
generalisations of twisted affine Lie algebras. Using vertex-algebra
methods, Berman, Billig and Szmigielski constructed a large class of
irreducible representations of toroidal Lie algebras \cite{BSBYSJ}.
Billig and Lau developed constructions for TTLAs using vertex-algebra
methods together with the technique of thin coverings \cite{YULYBL}.
Bakalov and Kirk subsequently constructed representations of TTLAs
using twisted modules over affine vertex algebras together with
lattice vertex-algebra modules \cite{BKIRK}. The present paper is
inspired by the techniques used in \cite{ BKIRK, BSBYSJ, YULYB}.

Full toroidal Lie algebras contain important subalgebras called
generalised Virasoro toroidal Lie algebras (GVTLAs, in short).
These subalgebras contain the toroidal current algebra and its
central extension, together with the degree derivation in one
distinguished affine loop variable and the Laurent-polynomial
multiples of the degree derivations in the remaining directions.
Jiang and Meng studied the irreducible integrable representations
of GVTLAs \cite{JiangMeng}. This work was subsequently extended to
generalised Virasoro twisted toroidal Lie algebras
(GVTTLAs, in short) \cite{FJS}.

Our main objects of study are TTLAs and GVTTLAs. In the first part
of the paper, starting with a restricted module \(V\) for a twisted
affine Lie algebra, we construct a module for the twisted toroidal
Lie algebra \(\tau(\sigma)\). We further obtain integrable
\(\tau(\sigma)\)-modules from integrable twisted affine modules.
This extends Rao's construction to the twisted setting
\cite{Rao12}.

The second part is devoted to representations of the GVTTLA
\(\mathcal T(\sigma)\). Given a pair of modules \((V,W)\), where
\(V\) is a restricted twisted affine module of fixed level and
\(W\) is a finite-dimensional irreducible
\(\mathfrak{gl}_n(\mathbb C)\)-module, we construct a
\(\mathcal T(\sigma)\)-module. Under suitable level conditions and
a compatible choice of the degree operator, we extend this action
to the Virasoro extension
\(\mathcal T(\sigma)_{\mathrm{Vir}}\) in the affine variable.
When \(V=L(\Lambda)\) is an irreducible integrable highest weight
twisted affine module, we prove that each lattice-coset component
of the resulting module is irreducible and integrable. These
constructions provide concrete realisations of the irreducible
integrable modules with finite-dimensional weight spaces appearing
in \cite{FJS, JiangMeng}, in the sector with positive affine central
charge and vanishing spatial central charges.

We now describe our main results. Let \(\Gamma\) be a hyperbolic
lattice of rank \(2n\), and let \(Q\) be a totally isotropic
sublattice of rank \(n\). Set
\[
\mathfrak a:=\mathbb C\otimes_{\mathbb Z}\Gamma,
\qquad
\mathfrak b:=\mathbb C\otimes_{\mathbb Z}Q,
\]
and let \(\hat{\mathfrak a}\) and \(\hat{\mathfrak b}\) denote
the associated Heisenberg Lie algebras. Consider the triangular
decomposition
\[
\hat{\mathfrak a}
=
\hat{\mathfrak a}_{-}\oplus
\hat{\mathfrak a}_{0}\oplus
\hat{\mathfrak a}_{+},
\]
and define the analogous decomposition for \(\hat{\mathfrak b}\).
For an even lattice \(M\), let \(\mathbb L_M\) denote the
corresponding lattice vertex algebra.

Given a finite-dimensional irreducible
\(\mathfrak{gl}_n\)-module \(W\), let
\(\mathcal A(W)_{1-k,0}\) be the unique irreducible graded quotient
of the affine \(\mathfrak{gl}_n\)-module induced from \(W\), where
the positive modes act trivially on \(W\) and the central form is
\[
(A,B)\longmapsto(1-k)\operatorname{tr}(AB).
\]
Throughout, restricted twisted affine modules are taken at a fixed
level and equipped with a compatible degree operator. The parameter
\(k\) denotes the level in the fractional-mode normalisation; thus
the integer-loop central element \(K_0\) acts as
\(\frac{k}{r}\operatorname{Id}\), where \(r\) is the order of
\(\sigma\).

Our main results are as follows.
\begin{itemize}
    \item
    Let \(V\) be a restricted twisted affine module. The space
    \[
    M
    :=
    V\otimes
    \bigl(\mathbb C[\Gamma]\otimes
    S(\hat{\mathfrak b}_{-})\bigr)
    \]
    becomes a \(\tau(\sigma)\)-module. If \(V\) is integrable,
    belongs to category \(\mathcal O\), and has nonzero level,
    then \(M\) is integrable.

    \item
    For \(\gamma\in\Gamma\), set
    \[
    M(\gamma)
    :=
    V\otimes
    \bigl(e^{\gamma+Q}\otimes
    S(\hat{\mathfrak b}_{-})\bigr).
    \]
    Each \(M(\gamma)\) is a \(\tau(\sigma)\)-submodule, and
    \(M(\gamma)\) is isomorphic to \(M(0)\) up to a twist by
    an explicitly defined automorphism. If \(V=L(\Lambda)\),
    then \(M(0)\) is a generalised highest weight
    \(\tau(\sigma)\)-module.

    \item
    Let \(V\) be a restricted twisted affine module of level
    \(k\). The space
    \[
    F_k(V,W)
    :=
    V\otimes
    \bigl(\mathbb C[\Gamma]\otimes
    S(\hat{\mathfrak a}_{-})\bigr)
    \otimes\mathcal A(W)_{1-k,0}
    \]
    becomes a \(\mathcal T(\sigma)\)-module. If \(V\) is an
    integrable module in category \(\mathcal O\) of positive
    level, then \(F_k(V,W)\) is a completely reducible
    integrable \(\mathcal T(\sigma)\)-module with
    finite-dimensional weight spaces.

    \item
    For \(\gamma\in\Gamma\), set
    \[
    F_k(V,W)(\gamma)
    :=
    V\otimes
    \bigl(e^{\gamma+Q}\otimes
    S(\hat{\mathfrak a}_{-})\bigr)
    \otimes\mathcal A(W)_{1-k,0}.
    \]
    Each \(F_k(V,W)(\gamma)\) is a
    \(\mathcal T(\sigma)\)-submodule. For \(V=L(\Lambda)\),
    these modules are irreducible and integrable, and each
    is isomorphic to \(F_k(L(\Lambda),W)(0)\) up to a twist
    by an explicitly defined automorphism. Moreover,
    \(F_k(L(\Lambda),W)(0)\) is a generalised highest weight
    \(\mathcal T(\sigma)\)-module.

    \item
    Under the noncritical-level conditions
    \[
    k\neq-h^\vee,\qquad
    1-k\neq0,\qquad
    1-k\neq-n\quad(n\geq2),
    \]
    we construct a Virasoro action using a modified
    Sugawara field. For modules whose degree operator
    satisfies \(d_0=-rL_0\), this gives an action of
    \(\mathcal T(\sigma)_{\mathrm{Vir}}\), with
    \(d(0)=-d_0/r\). Whenever this extension is defined,
    an irreducible integrable \(\mathcal T(\sigma)\)-module
    remains irreducible, and its current-algebra action
    remains integrable.
\end{itemize}
\begin{remark}: The paper focuses on integrable representations of
TTLAs and GVTTLAs.
For GVTTLAs, we extend the approach of Berman--Billig--Szmigielski \cite{BSBYSJ} to
this setting, using integrable highest weight twisted
affine modules as input. Although, Billig--Lau \cite{YULYBL} construct
representations of the larger full twisted toroidal
algebras, irreducibility need not be preserved upon
restriction to the subalgebra considered here.
We establish irreducibility and integrability directly
for \(\mathcal T(\sigma)\).
\end{remark}
\medskip
\noindent
\textbf{Organisation of the paper.}
We begin with the basic definitions of TTLAs in
Section~\ref{secb}. In Section~\ref{secv}, we introduce vertex
algebras and their principal examples, together with the notion
of twisted representations. Representations of TTLAs are studied
in Section~\ref{sect}. Finally, Sections~\ref{sec5} and
\ref{sgv} deal with the definitions and representations of
GVTTLAs.
\section{Twisted toroidal Lie algebras}\label{secb}

Let \(\mathfrak g\) be a simple finite-dimensional Lie algebra
of type \(A,D\), or \(E\). Let \(\mh\) be its Cartan subalgebra,
and let
\[
\Delta=\{\alpha_i':i\in I\}
\]
be its set of simple roots. Let \(\phi,\phi^+\), and \(\phi^-\)
denote its roots, positive roots, and negative roots, respectively.

Let \((\cdot\mid\cdot)\) be the nondegenerate symmetric invariant
bilinear form on \(\aff\), normalised so that long roots have
squared length \(2\). Let \(\sigma\) be a Dynkin diagram
automorphism of order \(r\), where \(r=1,2\), or \(3\), and put
\(\xi=e^{2\pi i/r}\). Write
\[
\mathfrak g=\bigoplus_{j\in\mathbb Z/r\mathbb Z}\mathfrak g_j,
\qquad
\mathfrak g_j
=
\{x\in\mathfrak g:\sigma(x)=\xi^j x\}.
\]
Subscripts on the eigenspaces are read modulo \(r\).
Since the form is \(\sigma\)-invariant,
\[
(a\mid b)=0
\quad\text{if}\quad
a\in\mathfrak g_p,\quad b\in\mathfrak g_q,
\quad p+q\not\equiv0\pmod r.
\]

The fixed point subalgebra \(\mathfrak g_0\) is simple,
and each \(\mathfrak g_j\), \(j\not\equiv0\pmod r\), is an
irreducible finite-dimensional \(\mathfrak g_0\)-module.
Let \(\mathfrak h_0\) be the fixed Cartan subalgebra,
and put \(\ell=\operatorname{rank}\mathfrak g_0\). Let
\[
I_0=\{1,\ldots,\ell\},
\qquad
\Delta_0=\{\alpha_i:i\in I_0\}
\]
be the set of simple roots of \(\mathfrak g_0\).
Denote its roots, positive roots, and negative roots by
\(\phi_0,\phi_0^+\), and \(\phi_0^-\), respectively, and its
long and short roots by \(\phi_0^\ell\) and \(\phi_0^s\).
Fix the triangular decomposition
\[
\mathfrak g_0
=
\mathfrak n_0^-\oplus\mathfrak h_0\oplus\mathfrak n_0^+.
\]

The affine Lie algebra associated with \(\aff\) is
\[
\haff
=
\bigl(\aff\otimes\mathbb C[t_0^{\pm1}]\bigr)
\oplus\mathbb CK_0\oplus\mathbb Cd_0,
\]
with brackets
\[
\begin{aligned}
[x\otimes t_0^p,y\otimes t_0^q]
&=[x,y]\otimes t_0^{p+q}
+p(x\mid y)\delta_{p+q,0}K_0,\\
[d_0,x\otimes t_0^p]
&=p\,x\otimes t_0^p,\\
[K_0,\haff]&=0.
\end{aligned}
\]
Extend \(\sigma\) to \(\haff\) by
\[
\sigma(x\otimes t_0^p)
=\xi^{-p}\sigma(x)\otimes t_0^p,
\qquad
\sigma(K_0)=K_0,
\qquad
\sigma(d_0)=d_0.
\]
Its fixed point subalgebra is the twisted affine Lie algebra
\[
\haff(\sigma)
=
\bigoplus_{j=0}^{r-1}
\bigl(\aff_j\otimes t_0^j\mathbb C[t_0^{\pm r}]\bigr)
\oplus\mathbb CK_0\oplus\mathbb Cd_0.
\]

Set
\[
A_{n+1}
=\mathbb C[t_0^{\pm1},t_1^{\pm1},\ldots,t_n^{\pm1}],
\qquad
A_n=\mathbb C[t_1^{\pm1},\ldots,t_n^{\pm1}],
\]
and write \(t^m=t_1^{m_1}\cdots t_n^{m_n}\) for
\(m\in\mathbb Z^n\). The multiloop algebra is
\[
\mathcal\tau_{n+1}(\mathfrak g)=\mathfrak g\otimes A_{n+1},
\]
with bracket
\[
[a\otimes t_0^{m_0}t^m,b\otimes t_0^{p_0}t^p]
=
[a,b]\otimes t_0^{m_0+p_0}t^{m+p}.
\]

Let
\[
\mathcal K
=
\frac{\displaystyle\bigoplus_{i=0}^{n}A_{n+1}K_i}
{\displaystyle
 \operatorname{span}_{\mathbb C}
 \left\{
 \left(m_0K_0+\sum_{i=1}^{n}m_iK_i\right)
 \otimes t_0^{m_0}t^m:
 m_0\in\mathbb Z,\ m\in\mathbb Z^n
 \right\}}.
\]
We use the same notation for elements and their images in
this quotient. The central extension
\[
\hat{\mathcal\tau}'_{n+1}(\mathfrak g)
=
\mathcal\tau_{n+1}(\mathfrak g)\oplus\mathcal K
\]
has brackets
\[
\begin{aligned}
&[a\otimes t_0^{m_0}t^m,b\otimes t_0^{p_0}t^p]\\
&\quad=
[a,b]\otimes t_0^{m_0+p_0}t^{m+p}
+(a\mid b)\sum_{i=0}^{n}
m_iK_i\otimes t_0^{m_0+p_0}t^{m+p},
\end{aligned}
\]
and
\[
[\mathcal K,\hat{\mathcal\tau}'_{n+1}(\mathfrak g)]=0.
\]

Let \(D=\bigoplus_{i=0}^{n}\mathbb Cd_i\), where
\[
\begin{aligned}
[d_i,x\otimes t_0^{m_0}t^m]
&=m_i x\otimes t_0^{m_0}t^m,\\
[d_i,K_j\otimes t_0^{m_0}t^m]
&=m_iK_j\otimes t_0^{m_0}t^m,\\
[d_i,d_j]&=0.
\end{aligned}
\]
The resulting Lie algebra
\[
\hat{\mathcal\tau}_{n+1}(\mathfrak g)
=
\hat{\mathcal\tau}'_{n+1}(\mathfrak g)\oplus D
\]
is the untwisted toroidal Lie algebra.

Extend \(\sigma\) to the multiloop algebra by
\[
\sigma(x\otimes t_0^{m_0}t^m)
=
\xi^{-m_0}\sigma(x)\otimes t_0^{m_0}t^m.
\]
Its fixed point subalgebra is
\[
\mathcal\tau_{n+1}(\mathfrak g,\sigma)
=
\bigoplus_{m_0\in\mathbb Z}
\mathfrak g_{m_0}\otimes t_0^{m_0}A_n.
\]
Let
\[
\mathcal K'
=
\frac{
\displaystyle
\bigoplus_{i=0}^{n}
\mathbb C[t_0^{\pm r},t_1^{\pm1},\ldots,t_n^{\pm1}]K_i
}{
\displaystyle
\operatorname{span}_{\mathbb C}
\left\{
\left(rm_0K_0+\sum_{i=1}^{n}m_iK_i\right)
\otimes t_0^{rm_0}t^m:
m_0\in\mathbb Z,\ m\in\mathbb Z^n
\right\}
}.
\]
Then \(\mathcal K'\) is naturally identified with the
corresponding graded subspace of \(\mathcal K\).
The twisted toroidal Lie algebra is
\[
\tau(\sigma)
=
\mathcal\tau_{n+1}(\mathfrak g,\sigma)
\oplus\mathcal K'\oplus D,
\]
with brackets inherited from
\(\hat{\mathcal\tau}_{n+1}(\mathfrak g)\).
The level \(k\) will refer to the central action on a
representation, rather than to a coefficient in the
defining Lie bracket.

For convenience, set
\[
\begin{aligned}
A_{n+1}(\sigma)
&=\mathbb C[t_0^{\pm r},t_1^{\pm1},\ldots,t_n^{\pm1}],\\
A_{n+1}^+(\sigma)
&=t_0^r\mathbb C[t_0^r,t_1^{\pm1},\ldots,t_n^{\pm1}],\\
A_{n+1}^-(\sigma)
&=t_0^{-r}\mathbb C[t_0^{-r},t_1^{\pm1},\ldots,t_n^{\pm1}].
\end{aligned}
\]
Define
\[
\begin{aligned}
\tau(\sigma)^+
={}&
(\mathfrak n_0^+\otimes A_n)
\oplus(\aff_0\otimes A_{n+1}^+(\sigma))\\
&\oplus
\bigoplus_{j=1}^{r-1}
\aff_j\otimes t_0^j
\mathbb C[t_0^r,t_1^{\pm1},\ldots,t_n^{\pm1}]\\
&\oplus\sum_{i=0}^{n}A_{n+1}^+(\sigma)K_i,
\end{aligned}
\]
\[
\begin{aligned}
\tau(\sigma)^-
={}&
(\mathfrak n_0^-\otimes A_n)
\oplus(\aff_0\otimes A_{n+1}^-(\sigma))\\
&\oplus
\bigoplus_{j=1}^{r-1}
\aff_j\otimes t_0^{j-r}
\mathbb C[t_0^{-r},t_1^{\pm1},\ldots,t_n^{\pm1}]\\
&\oplus\sum_{i=0}^{n}A_{n+1}^-(\sigma)K_i,
\end{aligned}
\]
and
\[
\tau(\sigma)^0
=
(\mathfrak h_0\otimes A_n)
\oplus\sum_{i=0}^{n}A_nK_i\oplus D.
\]
Thus
\[
\tau(\sigma)
=
\tau(\sigma)^-\oplus\tau(\sigma)^0\oplus\tau(\sigma)^+.
\]

\subsection{Roots and the Weyl group}

The subalgebra
\[
\mathfrak h_{\tau(\sigma)}
=
\mh_0\oplus
\bigoplus_{i=0}^{n}\mathbb CK_i
\oplus\bigoplus_{i=0}^{n}\mathbb Cd_i
\]
plays the role of a Cartan subalgebra.
Extend each \(\alpha\in\mh_0^*\) by
\(\alpha(K_i)=\alpha(d_i)=0\). For \(0\leq i,j\leq n\), define
\[
\begin{aligned}
\delta_i(\mh_0)&=0,
&\delta_i(K_j)&=0,
&\delta_i(d_j)&=\delta_{ij},\\
\omega_i(\mh_0)&=0,
&\omega_i(K_j)&=\delta_{ij},
&\omega_i(d_j)&=0.
\end{aligned}
\]
Then
\[
\{\alpha_i,\delta_j,\omega_j:
i\in I_0,\ 0\leq j\leq n\}
\]
is a basis of \(\mathfrak h_{\tau(\sigma)}^*\).

Extend the form induced on \(\mh_0^*\) to a nondegenerate
symmetric bilinear form on
\(\mathfrak h_{\tau(\sigma)}^*\) by
\[
\begin{aligned}
\langle\alpha_i\mid\alpha_j\rangle
&=(\alpha_i\mid\alpha_j),\\
\langle\alpha_i\mid\delta_j\rangle
&=\langle\alpha_i\mid\omega_j\rangle=0,\\
\langle\delta_i\mid\omega_j\rangle
&=\delta_{ij},\\
\langle\delta_i\mid\delta_j\rangle
&=\langle\omega_i\mid\omega_j\rangle=0.
\end{aligned}
\]
For \(m=(m_0,\ldots,m_n)\in\mathbb Z^{n+1}\), write
\[
m\delta=\sum_{i=0}^{n}m_i\delta_i.
\]

Let \(\phi_j\) denote the nonzero \(\mh_0\)-weights of
\(\mathfrak g_j\), and set
\[
\mathfrak g_{j,\alpha}
=
\{x\in\mathfrak g_j:
[h,x]=\alpha(h)x\text{ for all }h\in\mh_0\}.
\]
The roots of \(\tau(\sigma)\) are
\[
\begin{aligned}
\Phi(\sigma)
={}&
\{\alpha+m\delta:
m\in\mathbb Z^{n+1},\
\alpha\in\phi_{\overline{m_0}}\}\\
&\cup
\{m\delta:m\in\mathbb Z^{n+1},\ m\neq0\}.
\end{aligned}
\]
For \(\alpha\neq0\), the corresponding root space is
\[
\tau(\sigma)_{\alpha+m\delta}
=
\mathfrak g_{\overline{m_0},\alpha}
\otimes t_0^{m_0}t^m,
\]
where \(t^m=t_1^{m_1}\cdots t_n^{m_n}\).

The roots occurring in \(\tau(\sigma)^+\) are
\[
\begin{aligned}
\Phi(\sigma)^+
={}&
\{\alpha+m\delta:
\alpha\in\phi_0^+,\ m_0=0\}\\
&\cup
\{\alpha+m\delta:
\alpha\in\phi_{\overline{m_0}},\ m_0>0\}\\
&\cup
\{m\delta:m_0>0\},
\end{aligned}
\]
with \(m\in\mathbb Z^{n+1}\) throughout, and
\[
\Phi(\sigma)^-=-\Phi(\sigma)^+.
\]
The remaining nonzero roots \(m\delta\) with \(m_0=0\)
occur in \(\tau(\sigma)^0\).

\begin{definition}
A root \(\gamma\in\Phi(\sigma)\) is called \emph{real} if
\(\langle\gamma\mid\gamma\rangle\neq0\).
Thus
\[
\Phi(\sigma)^{\mathrm{re}}
=
\{\alpha+m\delta:
m\in\mathbb Z^{n+1},\
\alpha\in\phi_{\overline{m_0}}\}.
\]
The remaining roots are called \emph{imaginary}.
\end{definition}

For a real root \(\gamma=\alpha+m\delta\), define
\[
\gamma^\vee
=
\alpha^\vee+
\frac{2}{(\alpha\mid\alpha)}
\sum_{i=0}^{n}m_iK_i,
\qquad
\alpha^\vee=\frac{2\alpha^\sharp}{(\alpha\mid\alpha)},
\]
where \((\alpha^\sharp\mid h)=\alpha(h)\) for
\(h\in\mh_0\). Then \(\gamma(\gamma^\vee)=2\).
The associated reflection is
\[
s_\gamma(\lambda)
=
\lambda-\lambda(\gamma^\vee)\gamma,
\qquad
\lambda\in\mathfrak h_{\tau(\sigma)}^*.
\]
The \emph{Weyl group} of \(\tau(\sigma)\) is
\[
\mathcal W(\sigma)
=
\left\langle s_\gamma:
\gamma\in\Phi(\sigma)^{\mathrm{re}}\right\rangle.
\]
Each \(s_\gamma\) preserves
\(\langle\cdot\mid\cdot\rangle\), and
\(\mathcal W(\sigma)\) preserves
\(\Phi(\sigma)^{\mathrm{re}}\).

\subsection{The twisted affine subalgebra}

The algebra \(\tau(\sigma)\) contains the twisted affine
subalgebra \(\haff(\sigma)\), with Cartan subalgebra
\[
\hat{\mh}(\sigma)
=
\mh_0\oplus\mathbb CK_0\oplus\mathbb Cd_0.
\]
Its roots are
\[
\begin{aligned}
\hat\phi(\sigma)
={}&
\{\alpha+p\delta_0:
p\in\mathbb Z,\ \alpha\in\phi_{\overline p}\}\\
&\cup
\{p\delta_0:p\in\mathbb Z,\ p\neq0\},
\end{aligned}
\]
and its positive roots are
\[
\begin{aligned}
\hat\phi(\sigma)^+
={}&
\phi_0^+
\cup
\{\alpha+p\delta_0:
p>0,\ \alpha\in\phi_{\overline p}\}\\
&\cup\{p\delta_0:p>0\},
\qquad
\hat\phi(\sigma)^-=-\hat\phi(\sigma)^+.
\end{aligned}
\]

For \(r>1\), let \(\theta^0\) be the highest
\(\mathfrak g_0\)-weight of \(\mathfrak g_1\).
Thus
\[
\theta^0=
\begin{cases}
2\theta_s,&\mathfrak g=A_{2\ell},\\
\theta_s,&
\mathfrak g=A_{2\ell-1},D_{\ell+1},D_4,E_6,
\end{cases}
\]
where \(\theta_s\) is the highest short root of
\(\mathfrak g_0\). For \(r=1\), let \(\theta^0\) be the
highest root of \(\mathfrak g\).
Choose nonzero root vectors
\[
f^{(1)}_{\theta^0}\in
\mathfrak g_{1,-\theta^0},
\qquad
e^{(r-1)}_{\theta^0}\in
\mathfrak g_{r-1,\theta^0},
\]
normalised so that
\[
e_0=f^{(1)}_{\theta^0}\otimes t_0,
\qquad
f_0=e^{(r-1)}_{\theta^0}\otimes t_0^{-1},
\qquad
h_0=[e_0,f_0]
\]
form an \(\mathfrak{sl}_2\)-triple. Subscripts on the
eigenspaces are read modulo \(r\).

Set
\[
\alpha_0=\delta_0-\theta^0,
\qquad
\tilde I_0=I_0\cup\{0\}.
\]
Then
\[
\hat\Delta=\{\alpha_i:i\in\tilde I_0\},
\qquad
\{\alpha_0^\vee=h_0,\ \alpha_i^\vee:i\in I_0\}
\]
are the simple root and coroot systems of \(\haff(\sigma)\).
Let \(\{e_i,f_i:i\in\tilde I_0\}\) be its Chevalley
generators. For \(q\in\mathbb Z^n\), write
\[
e_{i,q}=e_i\otimes t^q,
\qquad
f_{i,q}=f_i\otimes t^q.
\]

\begin{thm}[\cite{RKPSSS}]\label{TG1}
The twisted toroidal Lie algebra \(\tau(\sigma)\) is
generated by
\[
\{e_{i,q},f_{i,q},d_j:
q\in\mathbb Z^n,\ i\in\tilde I_0,\ 0\leq j\leq n\}.
\]
\end{thm}

\subsection{Integrable representations}

\begin{definition}
A representation \(V\) of \(\tau(\sigma)\) is called
\emph{integrable} if:
\begin{enumerate}
    \item[(i)]
    \(V\) is a weight module with respect to
    \(\mathfrak h_{\tau(\sigma)}\), i.e.,
    \[
    V=\bigoplus_{\lambda\in
    \mathfrak h_{\tau(\sigma)}^*}V_\lambda,
    \]
    where
    \[
    V_\lambda
    =
    \{v\in V:
    hv=\lambda(h)v
    \text{ for all }h\in\mathfrak h_{\tau(\sigma)}\}.
    \]

    \item[(ii)]
    Every real-root vector acts locally nilpotently on \(V\).
\end{enumerate}
\end{definition}

\begin{prop}
Let \(V\) be an integrable \(\tau(\sigma)\)-module with
finite-dimensional weight spaces, and let
\[
P(V)=\{\lambda:V_\lambda\neq0\}.
\]
Then:
\begin{enumerate}
    \item[(i)]
    \(P(V)\) is invariant under \(\mathcal W(\sigma)\).

    \item[(ii)]
    For every \(\lambda\in P(V)\) and
    \(w\in\mathcal W(\sigma)\),
    \[
    \dim V_{w\lambda}=\dim V_\lambda.
    \]

    \item[(iii)]
    For every \(\lambda\in P(V)\) and
    \(\gamma\in\Phi(\sigma)^{\mathrm{re}}\),
    \[
    \lambda(\gamma^\vee)\in\mathbb Z.
    \]
    If \(\lambda(\gamma^\vee)>0\), then
    \(\lambda-\gamma\in P(V)\).
\end{enumerate}
\end{prop}

\begin{proof}
The proof follows from the standard arguments.
\end{proof}
 \section{Vertex algebra} \label{secv}

A \emph{vertex algebra} \(V\) is a vector space with a distinguished
vector $\lvert0\rangle$, a translation operator \(T\in\operatorname{End}(V)\),
and a linear map
\[
Y\colon V\longrightarrow
\operatorname{End}(V)[[z,z^{-1}]],
\qquad
Y(a,z)=\sum_{\nu\in\mathbb Z}a_{(\nu)}z^{-\nu-1},
\]
satisfying the following axioms:
\begin{enumerate}
    \item[(i)]
    For every fixed \(a,b\in V\), we have \(a_{(\nu)}b=0\)
    for sufficiently large \(\nu\), denoted \(\nu\gg0\).

    \item[(ii)]
    \(Y(\lvert0\rangle,z)\) is the identity operator, and
    \[
    \lvert0\rangle_{(-1)}a=a_{(-1)}\lvert0\rangle=a,
    \qquad
    a_{(\nu)}\lvert0\rangle=0\quad(\nu\geq0).
    \]

    \item[(iii)]
    \(T(a)=a_{(-2)}\lvert0\rangle\). Then
    \[
    [T,Y(a,z)]
    =Y(Ta,z)
    =\frac{\partial}{\partial z}Y(a,z),
    \qquad a\in V.
    \]

    \item[(iv)]
    The main axiom of a vertex algebra is the Borcherds identity,
    satisfied for all \(a,b,c\in V\) and \(k,m,\nu\in\mathbb Z\):
    \[
    \begin{aligned}
    &\sum_{s=0}^{\infty}(-1)^s\binom{\nu}{s}
    \Bigl(
        a_{(p+\nu-s)}\bigl(b_{(q+s)}c\bigr)
        -(-1)^\nu
        b_{(q+\nu-s)}\bigl(a_{(p+s)}c\bigr)
    \Bigr)\\
    &\qquad=
    \sum_{j=0}^{\infty}\binom{p}{j}
    (a_{(\nu+j)}b)_{(p+q-j)}c.
    \end{aligned}
    \]
\end{enumerate}

The vector \(\lvert0\rangle\) is called a vacuum vector, and the map
\(Y\colon V\longrightarrow\operatorname{End}(V)[[z,z^{-1}]]\)
is called the state-field correspondence. The linear operators
\(a_{(\nu)}\) on \(V\), for \(a\in V\) and \(\nu\in\mathbb Z\),
are called the modes of \(a\).

The following identities, which can be derived from the Borcherds
identity and the properties of the translation operator, play an
important role in the theory of vertex algebras:
\[
Y(a_{(-1)}b,z)=:Y(a,z)Y(b,z):,
\]
and
\[
Y(a_{(-s-1)}b,z)
=
\frac{1}{s!}
:\left(
\frac{\partial^s}{\partial z^s}Y(a,z)
\right)Y(b,z):,
\qquad a,b\in V,\quad s\geq0.
\]
Here the expression \(:Y(a,z)Y(b,z):\), for \(a,b\in V\),
is called the normally ordered product of the fields \(Y(a,z)\)
and \(Y(b,z)\), and is given by
\[
\sum_{\nu<0}a_{(\nu)}z^{-\nu-1}Y(b,z)
+
\sum_{\nu\geq0}Y(b,z)a_{(\nu)}z^{-\nu-1}.
\]

Let \(V_1\) and \(V_2\) be vertex algebras. Then the tensor product
\(V_1\otimes V_2\) also has a vertex algebra structure, with vacuum
vector \(\lvert0\rangle\otimes\lvert0\rangle\) and translation operator
\(T\otimes I+I\otimes T\). The state-field correspondence is given by
\[
\begin{aligned}
Y(a\otimes b,z)
&=Y(a,z)\otimes Y(b,z)\\
&=\sum_{k,m\in\mathbb Z}
a_{(k)}\otimes b_{(m)}z^{-k-m-2}.
\end{aligned}
\]
In terms of modes, we have
\[
(a\otimes b)_{(\nu)}
=
\sum_{k\in\mathbb Z}
a_{(k)}\otimes b_{(\nu-k-1)}.
\]

\subsection{Representations and twisted representations
of vertex algebras}

A \emph{representation} of a vertex algebra \(V\) is a vector
space \(M\) equipped with a linear map
\[
Y_M\colon V\longrightarrow
(\operatorname{End}M)[[z,z^{-1}]],
\qquad
a\longmapsto Y_M(a,z)
=\sum_{r\in\mathbb Z}a^M_{(r)}z^{-r-1}.
\]
For every \(a\in V\) and \(u\in M\), the modes satisfy
\(a^M_{(r)}u=0\) for all sufficiently large \(r\). The vacuum acts by
\[
Y_M(\lvert0\rangle,z)=I_M.
\]
Moreover, for all \(a,b\in V\), \(u\in M\), and
\(\nu,p,q\in\mathbb Z\), the modes satisfy the
\emph{Borcherds identity}
\[
\begin{aligned}
&\sum_{j\geq0}(-1)^j\binom{\nu}{j}
\left(
a^M_{(p+\nu-j)}b^M_{(q+j)}u
-
(-1)^{\nu+j}
b^M_{(q+\nu-j)}a^M_{(p+j)}u
\right)\\
&\qquad=
\sum_{j\geq0}\binom{p}{j}
(a_{(\nu+j)}b)^M_{(p+q-j)}u.
\end{aligned}
\]

An automorphism of a vertex algebra \(V\) is an invertible linear
map \(\sigma\colon V\to V\) such that
\[
\sigma(\lvert0\rangle)=\lvert0\rangle,
\qquad
\sigma(a_{(\nu)}b)
=(\sigma a)_{(\nu)}(\sigma b)
\]
for all \(a,b\in V\) and \(\nu\in\mathbb Z\).

Suppose that \(P\) is an automorphism of \(V\) of finite order,
so that \(P^N=I_V\) for some positive integer \(N\).
A \emph{\(P\)-twisted representation} of \(V\) is a vector
space \(M\) equipped with a linear map
\[
Y_M\colon V\longrightarrow
(\operatorname{End}M)[[z^{1/N},z^{-1/N}]],
\qquad
a\longmapsto Y_M(a,z)
=\sum_{s\in\frac1N\mathbb Z}a^M_{(s)}z^{-s-1},
\]
satisfying the following axioms:
\begin{enumerate}
    \item \textbf{Lower truncation.}
    For every \(a\in V\) and \(u\in M\), we have
    \(a^M_{(s)}u=0\) for all sufficiently large
    \(s\in\frac1N\mathbb Z\).

    \item \textbf{Vacuum and equivariance.}
    For every \(a\in V\),
    \[
    Y_M(\lvert0\rangle,z)=I_M,
    \qquad
    Y_M(Pa,z)=Y_M(a,e^{2\pi i}z).
    \]
    Here the second identity uses the formal substitution
    \(z^{1/N}\mapsto e^{2\pi i/N}z^{1/N}\).

    \item \textbf{Twisted Borcherds identity.}
    For \(a,b\in V\), \(u\in M\), \(\nu\in\mathbb Z\), and
    \(p,q\in\frac1N\mathbb Z\) with
    \(Pa=e^{-2\pi ip}a\), we have
    \[
    \begin{aligned}
    &\sum_{j\geq0}(-1)^j\binom{\nu}{j}
    \left(
        a^M_{(p+\nu-j)}\bigl(b^M_{(q+j)}u\bigr)
        -
        (-1)^\nu
        b^M_{(q+\nu-j)}\bigl(a^M_{(p+j)}u\bigr)
    \right)\\
    &\qquad=
    \sum_{j\geq0}\binom{p}{j}
    (a_{(\nu+j)}b)^M_{(p+q-j)}u.
    \end{aligned}
    \]
\end{enumerate}
\subsection{Lattice vertex algebra}

Let \(\mathbb M\) be an integral lattice of rank \(s\), i.e.,
a free Abelian group of rank \(s\) with a nondegenerate symmetric
bilinear form
\[
(.|.)\colon\mathbb M\times\mathbb M\longrightarrow\mathbb Z.
\]
Let us assume that \(\mathbb M\) is even, i.e.,
\((\alpha|\alpha)\in2\mathbb Z\) for all \(\alpha\in\mathbb M\).
Let
\[
\mathfrak m=\mathbb C\otimes_{\mathbb Z}\mathbb M,
\]
and extend the form \((.|.)\) to \(\mathfrak m\) using bilinearity.

The Heisenberg Lie algebra \(\hat{\mathfrak m}\) is defined as
\[
\hat{\mathfrak m}
=
\mathfrak m\otimes\mathbb C[t,t^{-1}]
\oplus\mathbb CK,
\]
with Lie brackets
\[
\begin{aligned}
[h_1\otimes t^m,h_2\otimes t^\nu]
&=m(h_1|h_2)\delta_{m,-\nu}K,\\
[\hat{\mathfrak m},K]&=0,
\end{aligned}
\qquad
h_1,h_2\in\mathfrak m,\quad m,\nu\in\mathbb Z.
\]
The Fock space of \(\hat{\mathfrak m}\) is defined as
\[
\mathcal F
:=
\operatorname{Ind}_{\mathfrak m[t]\oplus\mathbb CK}
^{\hat{\mathfrak m}}\mathbb C,
\]
where \(\mathfrak m[t]\) acts trivially on \(\mathbb C\) and \(K\)
acts as the identity. It is easy to see that
\[
\mathcal F
\cong
S(\mathfrak m\otimes t^{-1}\complex[t^{-1}])
\]
as vector spaces.

The space \(\mathcal F\) has a vertex algebra structure in which
the highest weight vector \(1\) plays the role of a vacuum vector.
The state-field correspondence is defined as follows:
\[
Y(h\otimes t^{-1},z)
=
\sum_{k\in\mathbb Z}h_{(k)}z^{-k-1},
\qquad
h\in\mathfrak m,\quad h_{(k)}=h\otimes t^k.
\]

Let \(\epsilon\colon\mathbb M\times\mathbb M\to\{\pm1\}\)
be a bi-multiplicative cocycle with the property
\[
\epsilon(\alpha,\beta)\epsilon(\beta,\alpha)
=(-1)^{(\beta|\alpha)}.
\]
Let \(\mathbb C_\epsilon[\mathbb M]\) be the twisted group algebra
with basis \(\{e^\alpha\}_{\alpha\in\mathbb M}\) and multiplication
\[
e^\alpha e^\beta
=
\epsilon(\alpha,\beta)e^{\alpha+\beta}.
\]
The representation of \(\hat{\mathfrak m}\) can be extended to
the space
\[
\mathbb L_{\mathbb M}
=
\mathcal F\otimes\mathbb C_\epsilon[\mathbb M]
\]
by the action
\[
h_{(m)}(\eta\otimes e^\beta)
=
\bigl(h_{(m)}\eta+\delta_{m,0}(h,\beta)\eta\bigr)
\otimes e^\beta,
\]
for \(h\in\mathfrak m\), \(m\in\mathbb Z\),
\(\eta\in\mathcal F\), and \(\beta\in\mathbb M\).

The space \(\mathbb L_{\mathbb M}\) has the structure of a vertex
algebra, called the lattice vertex algebra, with vacuum vector
\(\lvert0\rangle\otimes e^0\) and state-field correspondence generated by
\[
\begin{aligned}
Y^{\mathbb L_{\mathbb M}}(1\otimes e^\beta,z)
={}&e^\beta z^{\beta_0}
\exp\left(
-\sum_{\nu<0}\beta_{(\nu)}\frac{z^{-\nu}}{\nu}
\right)\\
&\times
\exp\left(
-\sum_{\nu>0}\beta_{(\nu)}\frac{z^{-\nu}}{\nu}
\right).
\end{aligned}
\]
In the above expression, \(z^{\beta_{(0)}}\) acts on
\(\mathbb L_{\mathbb M}\) by
\[
z^{\beta_{(0)}}(\eta\otimes e^\alpha)
=
z^{(\beta|\alpha)}(\eta\otimes e^\alpha),
\qquad
\eta\in\mathcal F,\quad \alpha,\beta\in\mathbb M.
\]

For \(\beta\in\mathbb M\), we now recall the useful generating
function defining the Schur-type polynomials \(S_q(\beta)\):
\[
\begin{aligned}
\exp\left(
-\sum_{\nu<0}\beta_{(\nu)}\frac{z^{-\nu}}{\nu}
\right)
&=
\exp\left(
\sum_{\nu\geq1}\beta_{(-\nu)}\frac{z^\nu}{\nu}
\right)\\
&=\sum_{q\geq0}S_q(\beta)z^q.
\end{aligned}
\]
Recall that if \(\{h_i,h^i:1\leq i\leq s\}\) are dual bases
of \(\mathfrak m\), then the conformal vector \(\omega\) of
\(\mathbb L_{\mathbb M}\) is given by
\[
\omega
=
\frac12\sum_{i=1}^{s}
{h_i}_{(-1)}{h^i}_{(-1)}\lvert0\rangle,
\qquad
Y^{\mathbb L_{\mathbb M}}(\omega,z)
=
\sum_{p\in\integers}
L_p^{\mathbb L_{\mathbb M}}z^{-p-2},
\]
where \(L_0\) acts diagonalisably on \(\mathbb L_{\mathbb M}\).
More precisely,
\[
\begin{aligned}
&L_0^{\mathbb L_{\mathbb M}}
\bigl(
{h_1}_{(-\nu_1)}\cdots{h_s}_{(-\nu_s)}
\otimes e^\alpha
\bigr)\\
&\qquad=
\left(
\sum_{j=1}^{s}\nu_j+\frac{(\alpha,\alpha)}2
\right)
\bigl(
{h_1}_{(-\nu_1)}\cdots{h_s}_{(-\nu_s)}
\otimes e^\alpha
\bigr),
\end{aligned}
\]
where \(\nu_j>0\), \(h_j\in\mathfrak m\), and
\(\alpha\in\mathbb M\).

\subsection{Affine vertex algebra}

Let \(\mathfrak g\) be a simple finite-dimensional Lie algebra
of type \(X_\ell\), where \(X=A,D\), or \(E\). Consider the Lie
algebra
\[
\hat{\mathfrak g}
=
\mathfrak g\otimes\mathbb C[t,t^{-1}]
\oplus\mathbb CK,
\]
with brackets
\[
\begin{aligned}
[a\otimes t^m,b\otimes t^\nu]
&=[a,b]\otimes t^{m+\nu}
+m\delta_{m,-\nu}(a|b)K,\\
[K,a\otimes t^m]&=0.
\end{aligned}
\]

Let \(k\in\mathbb C\). The universal affine vertex algebra
is defined as
\[
V_k(\mathfrak g)
=
U(\hat{\mathfrak g})
\otimes_{U(\mathfrak g\otimes\mathbb C[t]\oplus\mathbb CK)}
\mathbb C,
\]
where \(\mathfrak g\otimes\mathbb C[t]\) acts trivially on
\(\mathbb C\) and \(K\) acts as multiplication by \(k\).

The \(\hat{\mathfrak g}\)-module \(V_k(\mathfrak g)\) has a
natural vertex algebra structure with \(\lvert0\rangle=1\otimes1\) as
a vacuum vector.

Identify \(a\in\mathfrak g\) with \(a_{(-1)}\lvert0\rangle\in V_{k}(\mathfrak{g})\).
Thus the field corresponding to \(a_{(-1)}\lvert0\rangle\) is given by
\[
Y(a_{(-1)}\lvert0\rangle,z)
=
Y(a,z)
=
\sum_{\nu\in\mathbb Z}a_{(\nu)}z^{-\nu-1}.
\]
Let
\[
\hat{\mathfrak g}'(\sigma)
:=
[\hat{\mathfrak g}(\sigma),\hat{\mathfrak g}(\sigma)]
\]
be the derived algebra of the twisted affine Kac--Moody algebra
\(\hat{\mathfrak g}(\sigma)\).

\begin{thm}[\cite{KacRR}, Theorem 18.3]
Any restricted representation \(W\) of level \(m\) of the twisted
affine Lie algebra \(\hat{\aff}_\sigma\) uniquely extends to a
\(\sigma\)-twisted representation of the universal affine vertex
algebra \(V_m(\aff)\).
\end{thm}

\begin{proof}
By \cite{KacRR}, the result holds for \(\hat{\aff}'_\sigma\).
Hence it holds for \(\hat{\aff}_\sigma\).
\end{proof}

Let \(V\) be a \(\sigma\)-twisted \(V_m(\mathfrak g)\)-module,
where \(\sigma\) has order \(r\) and \(m\neq-h^\vee\).
Let \(L_0^V\) be its Sugawara operator. Define
\[
d_0^V=-rL_0^V.
\]
Then
\[
[d_0^V,a_{(u)}^V]
=
ru\,a_{(u)}^V,
\]
so \(d_0^V\) represents the degree derivation \(d_0\) under
\[
a\otimes t_0^{a_0}\longmapsto a_{(a_0/r)}^V.
\] 
\begin{remark}
The twisted affine Lie algebra module $V$ of level $k$ will always mean that the normalised center of twisted affine Lie algebra $r K_0$ acts as a scalar $k$ on $V$.
\end{remark}
 \section{Representations of $\tau(\sigma)$} \label{sect}
\subsection{Hyperbolic lattice and Fock spaces}
Let \(\Gamma\) be a hyperbolic lattice with \(2n\) generators
\(\{\delta_1,\ldots,\delta_n,d_1,\ldots,d_n\}\), endowed with
the symmetric nondegenerate bilinear form
\[
(\delta_i,\delta_j)=(d_i,d_j)=0,
\qquad (\delta_i,d_j)=\delta_{i,j},
\qquad 1\leq i,j\leq n.
\]
Let \(Q\) be the sublattice spanned by \(\delta_1,\ldots,\delta_n\),
and set
\[
\mathfrak a=\mathbb C\otimes_{\mathbb Z}\Gamma,
\qquad \mathfrak b=\mathbb C\otimes_{\mathbb Z}Q.
\]
Let
\[
\ha=\mathfrak a\otimes\mathbb C[t^{\pm1}]\oplus\mathbb Cc
\]
be the associated Heisenberg Lie algebra, with triangular decomposition
\(\ha={\ha}_{-}\oplus{\ha}_{0}\oplus{\ha}_{+}\), where
\[
\begin{aligned}
{\ha}_{-}&=\mathfrak a\otimes t^{-1}\mathbb C[t^{-1}],\\
{\ha}_{+}&=\mathfrak a\otimes t\mathbb C[t],\\
{\ha}_{0}&=\mathfrak a\oplus\mathbb Cc.
\end{aligned}
\]
Likewise, define \(\hb\) and \({\hb}_{-},{\hb}_{0},{\hb}_{+}\)
using \(\mathfrak b\). Since \(Q\) is totally isotropic,
\(\hb\) is abelian. Choose the lattice cocycle so that
\[
\epsilon(m\delta,\beta)=1,
\qquad m\in\mathbb Z^n,\quad\beta\in\Gamma.
\]

Let \(V\) be a restricted twisted affine module of level
\(k\neq0\), with fractional modes satisfying
\[
[x_{(u)},y_{(v)}]
=[x,y]_{(u+v)}+uk(x|y)\delta_{u,-v}\operatorname{Id}.
\]
Assume that \(V\) is equipped with \(d_0^V\) satisfying
\[
[d_0^V,x_{(u)}]=ru\,x_{(u)}.
\]
Thus the integer-loop central element \(K_0\) acts on \(V\)
as \(\frac{k}{r}\operatorname{Id}\).

The following is our main theorem.

\begin{thm}
The space
\[
M=V\otimes\bigl(\mathbb C[\Gamma]\otimes S({\hb}_{-})\bigr)
\]
forms a representation of \(\tau(\sigma)\) with the following action:
\[
\begin{aligned}
x\otimes t_0^s t^p
&\longmapsto(x\otimes e^{p\delta})_{\left(\frac sr\right)},\\
K_0\otimes t_0^{rs}t^p
&\longmapsto\frac{k}{r}(1\otimes e^{p\delta})_{(s-1)},\\
K_i\otimes t_0^{rs}t^p
&\longmapsto k(1\otimes\delta_{i_{(-1)}}e^{p\delta})_{(s)},\\
d_0\longmapsto d_0^M
&:=d_0^V\otimes\operatorname{Id}
-r\operatorname{Id}\otimes L_0^{\mathbb L_\Gamma},\\
d_i\longmapsto d_i^M
&:=\operatorname{Id}\otimes d_i(0),\qquad1\leq i\leq n.
\end{aligned}
\]
Here the field of \(x\otimes e^{p\delta}\) is
\(Y^V(x,z)\otimes Y(e^{p\delta},z)\).
\end{thm}

\begin{proof}
The current and central relations follow from the proof of Theorem 4.2 of \cite{BKIRK}. The relations involving the
spatial degree derivations follow from
\[
[d_i(0),Y(e^{p\delta},z)]=p_iY(e^{p\delta},z).
\]
We will be done if we prove the relations involving \(d_0^M\).
We need the following brackets:
\[
\begin{aligned}
[L_0^{\mathbb L_\Gamma},e^{p\delta}_{(s)}]
&=-(s+1)e^{p\delta}_{(s)},\\
[L_0^{\mathbb L_\Gamma},(\delta_{i_{(-1)}}e^{p\delta})_{(s)}]
&=-s(\delta_{i_{(-1)}}e^{p\delta})_{(s)}.
\end{aligned}
\]
We start with
\[
\begin{aligned}
&[d_0^M,(x\otimes e^{p\delta})_{\left(\frac sr\right)}]\\
&\quad=\left[d_0^M,\sum_{a\in\mathbb Z}
x_{\left(\frac sr-a\right)}\otimes e^{p\delta}_{(a-1)}\right]\\
&\quad=\sum_{a\in\mathbb Z}(s-ra)
x_{\left(\frac sr-a\right)}\otimes e^{p\delta}_{(a-1)}
+\sum_{a\in\mathbb Z}ra\,
x_{\left(\frac sr-a\right)}\otimes e^{p\delta}_{(a-1)}\\
&\quad=s(x\otimes e^{p\delta})_{\left(\frac sr\right)}.
\end{aligned}
\]
For \(K_0\), consider
\[
\begin{aligned}
\left[d_0^M,\frac{k}{r}(1\otimes e^{p\delta})_{(s-1)}\right]
&=ks(1\otimes e^{p\delta})_{(s-1)}\\
&=rs\left(\frac{k}{r}(1\otimes e^{p\delta})_{(s-1)}\right).
\end{aligned}
\]
Likewise,
\[
[d_0^M,k(1\otimes\delta_{i_{(-1)}}e^{p\delta})_{(s)}]
=rs\,k(1\otimes\delta_{i_{(-1)}}e^{p\delta})_{(s)}.
\]
Finally, let \(f\in S({\hb}_{-})\) be homogeneous of degree \(a\).
For \(\beta\in\Gamma\),
\[
\begin{aligned}
d_0^M(v\otimes e^\beta\otimes f)
&=d_0^Vv\otimes e^\beta\otimes f
-r\left(a+\frac{(\beta,\beta)}2\right)
v\otimes e^\beta\otimes f,\\
d_i^M(v\otimes e^\beta\otimes f)
&=(d_i,\beta)v\otimes e^\beta\otimes f.
\end{aligned}
\]
It follows that \([d_0^M,d_i^M]=0\).
\end{proof}

Now \(M\) can be written as
\[
M=\bigoplus_{\lambda\in\Gamma/Q}M(\lambda),
\qquad
M(\lambda):=V\otimes
\bigl(e^{\lambda+Q}\otimes S({\hb}_{-})\bigr),
\]
where representatives of \(\Gamma/Q\) are chosen.
Each \(M(\lambda)\) is a \(\tau(\sigma)\)-submodule.

Before stating the next theorem, we recall the basic concepts.

Given an \(L\)-module \((W,\rho_W)\) and an automorphism
\(\Psi\) of \(L\), the twisted module \(W^\Psi\) is the same
vector space with action
\[
x\cdot_\Psi w=\rho_W(\Psi(x))w.
\]
\begin{definition}
Two \(L\)-modules \(V,W\) are isomorphic up to a twist by
\(\Psi\) if \(V\cong W^\Psi\).
\end{definition}

\begin{definition}
Let \(L=L^{-}\oplus L^{0}\oplus L^{+}\) be a Lie algebra
with a triangular decomposition, where \(L^{0}\oplus L^{+}\)
is a subalgebra and
\([L^{0},L^{+}]\subseteq L^{+}\).
An \(L\)-module \(M\) is called a \emph{generalised highest
weight module} if there exists a nonzero irreducible
\(L^{0}\)-submodule \(T\subseteq M\) such that
\[
L^{+}T=0,
\qquad
M=U(L)T.
\]
The module \(T\) is called its \emph{highest weight space}.
Equivalently, \(M\) is a quotient of the induced module
\[
U(L)\otimes_{U(L^{0}\oplus L^{+})}T,
\]
where \(L^{+}\) acts trivially on \(T\).
\end{definition}
Finally, we define an element of $\mathrm{Aut}(\tau(\sigma))$ which will play an important role in the results to follow.
\subsubsection*{{\bf{The automorphism \(F_\gamma\)}}}
For \(\gamma\in\Gamma\), put
\[
c_i=(\gamma,\delta_i),\qquad u_i=(\gamma,d_i),
\qquad N=(\gamma,m\delta).
\]
The integral change of variables
\[
e_0\longmapsto e_0,\qquad e_i\longmapsto e_i+rc_i e_0
\]
induces an automorphism of the current algebra and its central
extension. Extending it to the degree derivations and adding
central shifts gives the automorphism
\(F_\gamma:\tau(\sigma)\to\tau(\sigma)\) defined by
\[
\begin{aligned}
F_\gamma(x\otimes t_0^{rm_0+j}t^m)
&=x\otimes t_0^{rm_0+j+rN}t^m,\\
F_\gamma(t_0^{rm_0}t^mK_0)
&=t_0^{r(m_0+N)}t^mK_0,\\
F_\gamma(t_0^{rm_0}t^mK_i)
&=t_0^{r(m_0+N)}t^m(K_i+rc_iK_0),\\
F_\gamma(d_i)&=d_i+\frac{ru_i}{k}K_0,\\
F_\gamma(d_0)&=d_0-r\sum_{i=1}^{n}c_i d_i
-\frac{r^2}{2k}(\gamma,\gamma)K_0.
\end{aligned}
\]
The central shifts preserve brackets because \(K_0\) is central
and no bracket in \(\tau(\sigma)\) has a degree-derivation component.

\begin{theorem}\label{MT3}
\begin{enumerate}
\item[(i)] \(M(\gamma)\cong M(0)^{F_\gamma}\).
\item[(ii)] For \(V=L(\Lambda)\), the module \(M(0)\) is a
generalised highest weight \(\tau(\sigma)\)-module.
\item[(iii)] If \(V\) is an integrable twisted affine module in
category \(\mathcal O\), then every \(M(\gamma)\) is an
integrable \(\tau(\sigma)\)-module with finite-dimensional
weight spaces. In particular, \(M\) is integrable.
\end{enumerate}
\end{theorem}

\begin{proof}
\noindent\textup{(i)} We identify \(M(\gamma)\) and \(M(0)\)
as vector spaces by
\[
\psi_\gamma(v\otimes e^{\gamma+p\delta}\otimes f)
=v\otimes e^{p\delta}\otimes f,
\qquad f\in S({\hb}_{-}).
\]
Set \(S_a(m\delta)=0\) for \(a<0\). Since positive
\(\mathfrak b\)-modes annihilate \(S({\hb}_{-})\),
\[
Y(e^{m\delta},z)(e^{\gamma+p\delta}\otimes f)
=z^N e^{\gamma+(p+m)\delta}\otimes
\sum_{a\geq0}S_a(m\delta)z^a f.
\]
Now consider
\[
\begin{aligned}
&(x\otimes t_0^{m_0}t^m)
(v\otimes e^{\gamma+p\delta}\otimes f)\\
&\quad=\sum_{s\in\mathbb Z}
\left(x_{\left(\frac{m_0}{r}-s-1\right)}
\otimes e^{m\delta}_{(s)}\right)
(v\otimes e^{\gamma+p\delta}\otimes f)\\
&\quad=\sum_{\substack{q\in\mathbb Z\\q\equiv m_0\pmod r}}
x_{\left(\frac qr\right)}v
\otimes e^{\gamma+(p+m)\delta}
\otimes S_{\frac{q-m_0}{r}-N}(m\delta)f.
\end{aligned}
\]
On the other hand,
\[
\begin{aligned}
&F_\gamma(x\otimes t_0^{m_0}t^m)
(v\otimes e^{p\delta}\otimes f)\\
&\quad=(x\otimes t_0^{m_0+rN}t^m)
(v\otimes e^{p\delta}\otimes f)\\
&\quad=\sum_{\substack{q\in\mathbb Z\\q\equiv m_0\pmod r}}
x_{\left(\frac qr\right)}v
\otimes e^{(p+m)\delta}
\otimes S_{\frac{q-m_0-rN}{r}}(m\delta)f.
\end{aligned}
\]
Since \(\frac{q-m_0-rN}{r}=\frac{q-m_0}{r}-N\),
these expressions agree under \(\psi_\gamma\).

Likewise,
\[
\begin{aligned}
&(t_0^{rm_0}t^mK_0)
(v\otimes e^{\gamma+p\delta}\otimes f)\\
&\qquad=\frac{k}{r}
v\otimes e^{\gamma+(p+m)\delta}
\otimes S_{-m_0-N}(m\delta)f,
\end{aligned}
\]
whereas
\[
\begin{aligned}
&F_\gamma(t_0^{rm_0}t^mK_0)
(v\otimes e^{p\delta}\otimes f)\\
&\qquad=\frac{k}{r}
v\otimes e^{(p+m)\delta}
\otimes S_{-m_0-N}(m\delta)f.
\end{aligned}
\]
For \(1\leq i\leq n\), the negative modes \(\delta_i(q)\)
act on \(f\), the positive modes vanish, and the zero mode
acts on \(e^{\gamma+p\delta}\) as \(c_i\). Therefore
\[
\begin{aligned}
&(t_0^{rm_0}t^mK_i)
(v\otimes e^{\gamma+p\delta}\otimes f)\\
&\quad=k\sum_{q<0}v\otimes e^{\gamma+(p+m)\delta}
\otimes S_{q-m_0-N}(m\delta)\delta_i(q)f\\
&\qquad\quad+kc_i v\otimes e^{\gamma+(p+m)\delta}
\otimes S_{-m_0-N}(m\delta)f.
\end{aligned}
\]
The action of
\[
F_\gamma(t_0^{rm_0}t^mK_i)
=t_0^{r(m_0+N)}t^mK_i
+rc_i t_0^{r(m_0+N)}t^mK_0
\]
on \(v\otimes e^{p\delta}\otimes f\) gives the same expression
with \(\gamma\) omitted. This proves the required identity for \(K_i\).

Finally, for homogeneous \(f\) of degree \(a\),
\[
\begin{aligned}
&d_0^M(v\otimes e^{\gamma+p\delta}\otimes f)\\
&\quad=d_0^Vv\otimes e^{\gamma+p\delta}\otimes f
-r\left(a+(\gamma,p\delta)+\frac{(\gamma,\gamma)}2\right)
v\otimes e^{\gamma+p\delta}\otimes f.
\end{aligned}
\]
Since \(d_i^M\) acts on \(e^{p\delta}\otimes f\) as \(p_i\),
and \(K_0\) acts on \(M(0)\) as \(\frac{k}{r}\operatorname{Id}\),
\[
\begin{aligned}
&F_\gamma(d_0)(v\otimes e^{p\delta}\otimes f)\\
&\quad=d_0^Vv\otimes e^{p\delta}\otimes f
-r\left(a+\sum_{i=1}^{n}c_ip_i+\frac{(\gamma,\gamma)}2\right)
v\otimes e^{p\delta}\otimes f.
\end{aligned}
\]
These expressions agree under \(\psi_\gamma\).
Similarly, \(d_i^M\) on \(M(\gamma)\) and \(F_\gamma(d_i)\)
on \(M(0)\) both have eigenvalue \(p_i+u_i\).
Thus \(\psi_\gamma\) is the required intertwining map.

\medskip\noindent\textup{(ii)} Let \(v_\Lambda\) be the highest
weight vector of \(L(\Lambda)\). For \(q\in\mathbb Z^n\), set
\[
v_q=v_\Lambda\otimes e^{q\delta}\otimes1,
\qquad T_0=\mathbb Cv_\Lambda\otimes\mathbb C[Q]\otimes1.
\]
It is enough to prove that
\[
U(\tau(\sigma)^0)v_0=T_0,\qquad
\tau(\sigma)^+T_0=0,\qquad
U(\tau(\sigma))v_0=M(0),
\]
and that \(T_0\) is irreducible under \(\tau(\sigma)^0\).

To prove the first assertion, note that
\[
\begin{aligned}
(K_0\otimes t^m)v_q&=\frac{k}{r}v_{q+m},\\
(h\otimes t^m)v_q&=\Lambda(h)v_{q+m},\\
(K_i\otimes t^m)v_q&=0,\\
d_i^M v_q&=q_i v_q,\\
d_0^M v_q&=\Lambda(d_0)v_q,
\end{aligned}
\qquad h\in\mathfrak h_0,\quad1\leq i\leq n.
\]
Since \(k\neq0\), we have \(U(\tau(\sigma)^0)v_0=T_0\).
The operators \(d_i^M\) separate the vectors \(v_q\), and
\(K_0\otimes t^m\) shifts their indices. This proves that
\(T_0\) is irreducible under \(\tau(\sigma)^0\).

Next, for a current of temporal degree \(s\),
\[
(x\otimes t_0^s t^m)v_q
=\sum_{a\geq0}x_{\left(\frac sr+a\right)}v_\Lambda
\otimes e^{(q+m)\delta}\otimes S_a(m\delta).
\]
If \(s>0\), every affine mode on the right annihilates
\(v_\Lambda\). The same holds for \(s=0\) and
\(x\in\mathfrak n_0^+\). Moreover,
\(Y(e^{m\delta},z)\) and
\(Y(\delta_{i_{(-1)}}e^{m\delta},z)\) have only nonnegative
powers of \(z\) on \(e^{q\delta}\otimes1\).
Thus the positive central modes also annihilate \(v_q\), and
\[
\tau(\sigma)^+T_0=0.
\]

Finally, the elements \(x\otimes t_0^s\) act only on
\(L(\Lambda)\), and their negative modes generate that factor
from \(v_\Lambda\). For \(a>0\),
\[
\rho(K_i\otimes t_0^{-ra})
=k\operatorname{Id}\otimes\delta_i(-a),
\]
so these elements generate \(S({\hb}_{-})\).
Also, for every \(f\in S({\hb}_{-})\),
\[
(K_0\otimes t^m)(v\otimes e^{q\delta}\otimes f)
=\frac{k}{r}v\otimes e^{(q+m)\delta}\otimes f.
\]
Hence all lattice exponents are obtained, and
\[
U(\tau(\sigma))v_0=M(0).
\]
This proves that \(M(0)\) is a generalised highest weight module.

\medskip\noindent\textup{(iii)} By the standard complete
reducibility theorem for integrable affine modules in category
\(\mathcal O\), and the fact that $F_{\gamma}$ maps real roots of $\tau(\sigma)$ to real roots, by (i) it is enough to consider \(V=L(\Lambda)\) and to prove that
 \(M(0)\) is integrable.
Further, by Lemma 3.4 of \cite{KAC}, it is suffices to show that the elements of the set
\[
A=\{e_{i,q},f_{i,q}:0\leq i\leq\ell,\ q\in\mathbb Z^n\}
\]
act locally nilpotently. As shown in (ii),
\(M(0)=U(\tau(\sigma))v_0\), where
\(v_0=v_\Lambda\otimes e^0\otimes1\).
Each element of \(A\) has locally nilpotent adjoint action
on \(\tau(\sigma)\), by Lemma 3.4 of \cite{KAC} again, it is enough to prove local nilpotence on \(v_0\).

For \(1\leq i\leq\ell\),
\[
e_{i,q}v_0=0,
\qquad
f_{i,q}^{N}v_0
=f_i^Nv_\Lambda\otimes e^{Nq\delta}\otimes1.
\]
Thus \(f_{i,q}^{N}v_0=0\) for sufficiently large \(N\).

For the affine simple generators, write
\[
e_0=f^{(1)}_{\theta_s}\otimes t_0,
\qquad
f_0=e^{(r-1)}_{\theta_s}\otimes t_0^{-1}.
\]
Here \(\theta_s\) denotes the finite \(\mathfrak h_0\)-weight
occurring in \(f_0\); the superscripts are read modulo \(r\).
The notation is not an additional assumption that this weight
is a short root in every twisted type.
We have
\[
\begin{aligned}
e_{0,q}v_0
&=\sum_{a\geq0}
{f^{(1)}_{\theta_s}}_{\left(\frac1r+a\right)}v_\Lambda
\otimes e^{q\delta}\otimes S_a(q\delta)=0,\\
f_{0,q}v_0
&=\sum_{p\geq0}
{e^{(r-1)}_{\theta_s}}_{\left(p-\frac1r\right)}v_\Lambda
\otimes e^{q\delta}\otimes S_p(q\delta).
\end{aligned}
\]
Since \(Q\) is totally isotropic, repeated action gives
\[
\begin{aligned}
f_{0,q}^{N}v_0
={}&\sum_{p_1,\ldots,p_N\geq0}
{e^{(r-1)}_{\theta_s}}_{\left(p_N-\frac1r\right)}
\cdots
{e^{(r-1)}_{\theta_s}}_{\left(p_1-\frac1r\right)}v_\Lambda\\
&\qquad\otimes e^{Nq\delta}
\otimes\prod_{i=1}^{N}S_{p_i}(q\delta).
\end{aligned}
\]
All sums are locally finite by restrictedness.
Let \(\mu\) be the weight of a nonzero affine factor above.
Writing \(A=\sum_{i=1}^{N}p_i\), we obtain
\[
\mu=\Lambda+N\theta_s+(rA-N)\delta_0,
\]
where \(\delta_0(d_0)=1\).
Set
\[
a=(\Lambda,\delta_0),\qquad
b=(\Lambda,\theta_s),\qquad c=(\theta_s,\theta_s).
\]
Since \(a>0\), \(c>0\), and \(A\geq0\),
\[
\begin{aligned}
(\mu,\mu)-(\Lambda,\Lambda)
&=N^2c+2Nb+2(rA-N)a\\
&=N^2c+2N(b-a)+2rAa.
\end{aligned}
\]
Choose
\[
N_0=\max\left\{0,
\left\lceil\frac{2(a-b)}{c}\right\rceil\right\}.
\]
For \(N>N_0\), the last expression is positive, contradicting
\((\mu,\mu)\leq(\Lambda,\Lambda)\) for weights of the
integrable highest weight module \(L(\Lambda)\).
Hence \(f_{0,q}^{N}v_0=0\) for \(N>N_0\), proving integrability.

Finally, fix a weight \(\mu\) of \(M(\gamma)\).
The eigenvalues of \(d_i\), \(1\leq i\leq n\), determine
\(p\) uniquely. If \(f\in S({\hb}_{-})[a]\), then the required
affine \(d_0^V\)-eigenvalue is
\[
\xi=\mu(d_0)+\frac r2(\gamma+p\delta,\gamma+p\delta)+ra.
\]
The \(d_0^V\)-weights of a category \(\mathcal O\) module
are bounded above, so only finitely many \(a\geq0\) occur.
Each affine weight space and each \(S({\hb}_{-})[a]\) is
finite-dimensional. Thus \(M(\gamma)\) has finite-dimensional
weight spaces.

\end{proof}
\begin{remark}
For the twisted types considered in \cite{RKPSSS},
Theorem~6.7 identifies the level-one global Weyl module with
\[
W_{\mathrm{glob}}^\sigma(\Lambda_0)
\cong
L(\Lambda_0)\otimes\mathbb C[Q]
\otimes S(\hat{\mathfrak b}_{-})
=M(0),
\]
after matching the notation and conventions.
Thus our result also establishes the generalised highest
weight structure of this global Weyl module. 
\end{remark}

\section{Generalised Virasoro-twisted toroidal Lie algebras}
\label{sec5}

In this section, we recall the definitions of generalised
Virasoro-toroidal and generalised Virasoro-twisted toroidal
Lie algebras. Recall from Section~\ref{secb} that
\[
\hat{\mathcal\tau}'_{n+1}(\mathfrak g)
=
\mathcal\tau_{n+1}(\mathfrak g)\oplus\mathcal K.
\]
Let
\[
\mathcal D=\operatorname{Der}(A_{n+1})
=
\bigoplus_{i=0}^{n}A_{n+1}d_i,
\qquad
d_i=t_i\frac{\partial}{\partial t_i},
\]
and consider the subalgebra
\[
\mathcal D'_+
=
\mathbb Cd_0\oplus
\bigoplus_{i=1}^{n}A_{n+1}d_i.
\]
Here the subscript \(+\) is part of the notation and does
not indicate positive temporal degree.

The derivation algebra \(\mathcal D\) admits the following
\(\mathcal K\)-valued cocycles:
\[
\begin{aligned}
&\phi_1(d_i\otimes t_0^{m_0}t^m,\,
        d_j\otimes t_0^{s_0}t^s)\\
&\qquad=
-s_i m_j\sum_{p=0}^{n}
m_pK_p\otimes t_0^{m_0+s_0}t^{m+s},\\
&\phi_2(d_i\otimes t_0^{m_0}t^m,\,
        d_j\otimes t_0^{s_0}t^s)\\
&\qquad=
m_i s_j\sum_{p=0}^{n}
m_pK_p\otimes t_0^{m_0+s_0}t^{m+s}.
\end{aligned}
\]
Throughout this paper, we fix the cocycle \(\phi_1\).

The space
\[
\hat{\mathcal T}_{n+1}(\mathfrak g)
=
\hat{\mathcal\tau}'_{n+1}(\mathfrak g)
\oplus\mathcal D'_+
\]
is called the \emph{generalised Virasoro-toroidal Lie algebra}.
In addition to the current and central brackets, its defining
relations are
\[
\begin{aligned}
[d_0,a\otimes t_0^{m_0}t^m]
&=m_0a\otimes t_0^{m_0}t^m,\\
[d_0,K_j\otimes t_0^{m_0}t^m]
&=m_0K_j\otimes t_0^{m_0}t^m,\\
[d_0,d_i\otimes t_0^{m_0}t^m]
&=m_0d_i\otimes t_0^{m_0}t^m,
\end{aligned}
\]
where \(0\leq j\leq n\) and \(1\leq i\leq n\), together with
\[
[d_i\otimes t_0^{m_0}t^m,\,
a\otimes t_0^{s_0}t^s]
=
s_i a\otimes t_0^{m_0+s_0}t^{m+s},
\]
\[
\begin{aligned}
&[d_i\otimes t_0^{m_0}t^m,\,
K_j\otimes t_0^{s_0}t^s]\\
&\qquad=
s_iK_j\otimes t_0^{m_0+s_0}t^{m+s}
+\delta_{ij}\sum_{p=0}^{n}
m_pK_p\otimes t_0^{m_0+s_0}t^{m+s},
\end{aligned}
\]
and
\[
\begin{aligned}
&[d_i\otimes t_0^{m_0}t^m,\,
d_j\otimes t_0^{s_0}t^s]\\
&\qquad=
s_i d_j\otimes t_0^{m_0+s_0}t^{m+s}
-m_j d_i\otimes t_0^{m_0+s_0}t^{m+s}\\
&\qquad\quad
-s_i m_j\sum_{p=0}^{n}
m_pK_p\otimes t_0^{m_0+s_0}t^{m+s}.
\end{aligned}
\]
Here \(a\in\mathfrak g\), \(m_0,s_0\in\mathbb Z\),
\(m,s\in\mathbb Z^n\), and \(1\leq i,j\leq n\) in the
last bracket.

Replacing the current algebra and its centre by their
twisted counterparts, and setting
\[
\mathcal D'_+(r)
=
\mathbb Cd_0\oplus
\bigoplus_{i=1}^{n}A_{n+1}(\sigma)d_i,
\]
we obtain the \emph{generalised Virasoro-twisted toroidal
Lie algebra}
\[
\mathcal T(\sigma)
=
\hat{\mathcal T}_{n+1}(\mathfrak g,\sigma)
=
\hat{\mathcal\tau}'_{n+1}(\mathfrak g,\sigma)
\oplus\mathcal D'_+(r).
\]
Its brackets are the restrictions of the preceding relations.
In particular, \(\tau(\sigma)\) is a subalgebra of
\(\mathcal T(\sigma)\).

\subsection{Roots, Weyl group, and integrability}

The Cartan subalgebra is the same as for \(\tau(\sigma)\):
\[
\mathfrak h_{\mathcal T(\sigma)}
=
\mathfrak h_{\tau(\sigma)}
=
\mathfrak h_0\oplus
\bigoplus_{i=0}^{n}\mathbb CK_i
\oplus\bigoplus_{i=0}^{n}\mathbb Cd_i.
\]
We retain the notation \(\delta_i,\omega_i,m\delta\) and
the bilinear form
\(\langle\cdot\mid\cdot\rangle\) from Section~\ref{secb}.
Since
\[
[h,d_i\otimes t_0^{m_0}t^m]
=
(m\delta)(h)\,
d_i\otimes t_0^{m_0}t^m,
\]
the additional derivations have only imaginary degrees.
Consequently, the set of roots of \(\mathcal T(\sigma)\)
is again \(\Phi(\sigma)\), and its real-root spaces coincide
with those of \(\tau(\sigma)\).

A root \(\gamma\) is called \emph{real} if
\(\langle\gamma\mid\gamma\rangle\neq0\), and
\emph{imaginary} otherwise. Thus
\[
\Phi(\sigma)^{\mathrm{re}}
=
\{\alpha+m\delta:
m\in\mathbb Z^{n+1},\
\alpha\in\phi_{\overline{m_0}}\},
\qquad
\Phi(\sigma)^{\mathrm{im}}
=
\{m\delta:m\in\mathbb Z^{n+1}\setminus\{0\}\}.
\]
For \(\gamma=\alpha+m\delta\in\Phi(\sigma)^{\mathrm{re}}\),
its coroot and reflection are
\[
\gamma^\vee
=
\alpha^\vee+
\frac{2}{(\alpha\mid\alpha)}
\sum_{i=0}^{n}m_iK_i,
\qquad
s_\gamma(\lambda)
=
\lambda-\lambda(\gamma^\vee)\gamma.
\]
Hence \(\mathcal T(\sigma)\) has the same Weyl group
\[
\mathcal W(\sigma)
=
\left\langle s_\gamma:
\gamma\in\Phi(\sigma)^{\mathrm{re}}\right\rangle.
\]

\begin{definition}
A \(\mathcal T(\sigma)\)-module \(V\) is called
\emph{integrable} if it is a weight module with respect to
\(\mathfrak h_{\mathcal T(\sigma)}\) and every real-root
vector acts locally nilpotently on \(V\).
Equivalently, its restriction to \(\tau(\sigma)\) is
integrable.
\end{definition}

The Weyl-group properties established in
Section~\ref{secb} therefore apply unchanged. In particular,
for an integrable module \(V\) with finite-dimensional
weight spaces,
\[
wP(V)=P(V),
\qquad
\dim V_{w\lambda}=\dim V_\lambda
\quad
(w\in\mathcal W(\sigma),\ \lambda\in P(V)).
\]

\subsection{Triangular decomposition}

Retain the notation \(A_n\), \(A_{n+1}(\sigma)\), and
\(A_{n+1}^{\pm}(\sigma)\) from Section~\ref{secb}.
The triangular decomposition is
\[
\gtts
=
\gtts^-\oplus\gtts^0\oplus\gtts^+,
\]
where
\[
\gtts^\pm
=
\tau(\sigma)^\pm
\oplus\bigoplus_{i=1}^{n}
A_{n+1}^{\pm}(\sigma)d_i,
\]
and
\[
\gtts^0
=
(\mathfrak h_0\otimes A_n)
\oplus\sum_{i=0}^{n}A_nK_i
\oplus\bigoplus_{i=1}^{n}A_nd_i
\oplus\mathbb Cd_0.
\]
 We need to recall the following important notion:
 
 \subsection{The affine algebra \(\widehat{\mathfrak{gl}}_n\)}

Let
\[
\widehat{\mathfrak{gl}}_n
=
\mathfrak{gl}_n\otimes\mathbb C[t,t^{-1}]
\oplus\mathbb CC_1\oplus\mathbb CC_2
\]
with central elements \(C_1,C_2\) and Lie brackets
\[
[A\otimes t^p,B\otimes t^q]
=
[A,B]\otimes t^{p+q}
+p\delta_{p,-q}
\bigl(\operatorname{tr}(AB)C_1
+\operatorname{tr}(A)\operatorname{tr}(B)C_2\bigr).
\]
Write \(J_A(p)=A\otimes t^p\) (see \cite{BSBYSJ} for more details).

Let \(W\) be a finite-dimensional irreducible
\(\mathfrak{gl}_n\)-module with action \(\psi\).
For \(k_1,k_2\in\mathbb C\), extend \(W\) to a module for
\[
\mathfrak p
=
\mathfrak{gl}_n\otimes\mathbb C[t]
\oplus\mathbb CC_1\oplus\mathbb CC_2
\]
by
\[
J_A(0)w=\psi(A)w,\qquad
J_A(p)w=0\quad(p>0),\qquad
C_iw=k_iw.
\]
Consider the induced module
\[
\widetilde{\mathcal A}_{k_1,k_2}(W)
=
U(\widehat{\mathfrak{gl}}_n)
\otimes_{U(\mathfrak p)}W.
\]
It has a natural nonnegative grading obtained by assigning
degree \(s\) to \(J_A(-s)\), \(s>0\), and degree zero to \(W\).
Let \(\mathcal A_{k_1,k_2}(W)\) denote its unique irreducible
graded quotient. Then
\[
\mathcal A_{k_1,k_2}(W)
=\bigoplus_{a\geq0}\mathcal A_{k_1,k_2}(W)[a],
\qquad
\mathcal A_{k_1,k_2}(W)[0]=W,
\]
and every homogeneous component is finite-dimensional.

The grading operator \(N_J\) is defined by
\[
N_Jv=av
\quad
\bigl(v\in\mathcal A_{k_1,k_2}(W)[a]\bigr).
\]
Consequently,
\[
N_JW=0,\qquad [N_J,J_A(p)]=-pJ_A(p).
\]
The corresponding current fields are
\[
J_A(z)=\sum_{p\in\mathbb Z}J_A(p)z^{-p-1},
\]
with operator product expansions
\[
J_A(z)J_B(w)
\sim
\frac{k_1\operatorname{tr}(AB)
+k_2\operatorname{tr}(A)\operatorname{tr}(B)}
{(z-w)^2}
+\frac{J_{[A,B]}(w)}{z-w}.
\]
In our construction, we take
\(\mathcal A_{1-k,0}(W)\).

\section{Representations of $\mathcal{T}(\sigma)$}\label{sgv}
Now, we will concentrate on representation of generalised Virasoro-twisted toroidal Lie algebra $\mathcal{T}(\sigma)$. Let $V$ be a restricted module of twisted affine Lie algebra $\hat{\mathfrak{g}}(\sigma)$ with level $k$ and consider the unique graded quotient
$\mathcal{A}_{1-k, 0}(W)$ defined above.

Its current fields are $J_{ij}(z)=\sum_{p\in \mathbb{Z}}J_{ij}(p)z^{-p-1}$ with $J_{ij}(p) := E_{ij} \otimes u^{p}.$
These modes satisfy the following brackets on $\mathcal{A}_{1-k, 0}(W)$

$$[J_{ij}(p),J_{kl}(q)]=\delta_{jk}J_{il}(p+q)-\delta_{il}J_{kj}(p+q) +  \delta_{p, -q } p (1-k)\mathrm{trace}(E_{ij}E_{kl})$$

Consider the space 

$$\mathcal{F}_{k}(V,W)=V\otimes (\mathbb{C}[\Gamma]\otimes S(\hat{\mathfrak{a}}_{-}))\otimes \mathcal{A}_{1-k, 0}(W)$$

Consider the fields
$$X_{a,m}(z)=Y^{V}(a,z)\otimes Y(e^{m\delta},z)\otimes I;$$
$$C_{0,m}(z)=\frac{k}{r} I \otimes  Y(e^{m\delta},z) \otimes I;$$
$$C_{i,m}(z)= kI \otimes  Y(\delta_{i_{(-1)}}e^{m\delta},z)\otimes I.$$
$$D_{i,m}(z)=I\otimes Y(d_{i_{(-1)}}e^{m\delta},z)\otimes I + \sum_{j=1}^{n}m_{j} I \otimes Y(e^{m\delta},z)\otimes J_{ji}(z).$$
Now define the map of  $\varphi : \mathcal{T}(\sigma) \rightarrow \mathrm{End} \,\mathcal{F}_{k}(V,W)$ as follows:
$$\varphi(a \otimes t_{0}^{m_{0}}t^{m})=(X_{a,m})_{(\frac{m_{0}}{r})}$$
$$\varphi(K_{0}\otimes t_{0}^{rm_{0}}t^{m})= (C_{0, m})_{(m_0 -1)}$$
$$\varphi(K_{i}\otimes t_{0}^{rm_{0}}t^{m})=(C_{i,m})_{(m_{0})}$$
$$\varphi(d_0) = d_0^{V} \otimes I \otimes I - r I \otimes L_0^{\mathbb{L}_{\Gamma}} \otimes I - rI \otimes I \otimes N_{J}$$
$$\varphi(d_{i}\otimes t_{0}^{rm_{0}}t^m)=(D_{i,m})_{(m_0)}$$
In the current assignment, \(a\) belongs to the eigenspace
compatible with \(m_0\), namely
\[
\sigma a=e^{-2\pi i m_0/r}a.
\]
Let \(r\) be the order of \(\sigma\), and let \(n\) be the
number of spatial variables. Let \(V\) be a restricted
\(\sigma\)-twisted module for \(V_k(\mathfrak g)\), equipped
with an operator \(d_0^V\) satisfying
\[
[d_0^V,a_{(u)}^V]=ru\,a_{(u)}^V.
\]
We use the fractional-mode level convention
\[
[a_{(u)}^V,b_{(v)}^V]
=
[a,b]_{(u+v)}^V
+uk(a|b)\delta_{u+v,0}I_V.
\]

\begin{thm}\label{th1}
With the above assignments, the space
\(\mathcal F_k(V,W)\) becomes a
\(\mathcal T(\sigma)\)-module. Further, if $V$ has finite dimensional weight spaces as $\hat{\mathfrak{g}(\sigma)}$ module and its $d_0^{V}$-weights are bounded above, then \(\mathcal F_k(V,W)\) has finite dimensional weight spaces with respect to $\mathcal{T}(\sigma)$.

\end{thm}

\begin{proof}
Restrictedness ensures that the coefficients of the
displayed fields are well-defined operators on
\(\mathcal F_k(V,W)\).

For \(m,p\in\mathbb Z^n\), set \(s=m+p\), and write
\[
E_s=e^{s\delta},
\qquad
\delta_m=\sum_{j=1}^n m_j\delta_j,
\]
\[
F_m(s)=\delta_m(-1)E_s,
\qquad
U_m(s)=\sum_{j=1}^n m_j C_{j,s}.
\]
Here and below, identity factors are suppressed, and
field labels also denote the corresponding states, i.e., 
\[
C_{i,m}(z)
= kI_V\otimes Y(\delta_i(-1)e^{m\delta},z)\otimes I_{\mathcal A}
\]
is written simply as
\[
C_{i,m}(z)=kY(\delta_i(-1)e^{m\delta},z).
\] and \[
C_{i,m}:=\mathbf1\otimes\delta_i(-1)e^{m\delta}\otimes\mathbf1
.
\]
Thus
\[
kE_s=rC_{0,s},
\qquad
U_m(s)=kF_m(s).
\]

The following table encodes the key products:
\[
\renewcommand{\arraystretch}{1.7}
\begin{array}{|c|c|c|}
\hline
(A,B)&A_{(0)}B&A_{(1)}B\\
\hline
(X_{a,m},X_{b,p})
&
X_{[a,b],s}+(a|b)U_m(s)
&
r(a|b)C_{0,s}
\\
\hline
(D_{i,m},X_{a,p})
&
p_iX_{a,s}
&
0
\\
\hline
(D_{i,m},C_{0,p})
&
p_iC_{0,s}
&
0
\\
\hline
(D_{i,m},C_{j,p}),\ j\geq1
&
p_iC_{j,s}+\delta_{ij}U_m(s)
&
r\delta_{ij}C_{0,s}
\\
\hline
(D_{i,m},D_{j,p})
&
p_iD_{j,s}-m_jD_{i,s}-p_im_jU_m(s)
&
-rp_im_jC_{0,s}
\\
\hline
\end{array}
\]
All products of index at least \(2\) in this table
vanish. Current--central and central--central products
of nonnegative index also vanish.

We explain the auxiliary contributions to the last row.
The isotropic lattice identities give
\[
(E_m)_{(-1)}E_p=E_s,
\qquad
(E_m)_{(-2)}E_p=F_m(s).
\]
Put
\[
G_i(m)=\sum_{a=1}^n m_aE_{ai},
\qquad
H_{i,m}=d_i(-1)E_m,
\qquad
B_{i,m}=E_m\otimes J(G_i(m)),
\]
where \(J(A)\) denotes the auxiliary current state
\(J_A(-1)\mathbf1\). Then
\[
D_{i,m}=H_{i,m}+B_{i,m}.
\]
We have the matrix identities
\[
[G_i(m),G_j(p)]
=
p_iG_j(m)-m_jG_i(p)
\]
and
\[
\operatorname{tr}(G_i(m)G_j(p))=p_im_j.
\]

The mixed products are
\[
(H_{i,m})_{(0)}B_{j,p}
=
p_iE_s\otimes J(G_j(p)),
\]
\[
(B_{i,m})_{(0)}H_{j,p}
=
-m_jE_s\otimes J(G_i(m)),
\]
and
\[
(H_{i,m})_{(1)}B_{j,p}
=
(B_{i,m})_{(1)}H_{j,p}=0.
\]
The auxiliary affine central term gives
\[
\begin{aligned}
(B_{i,m})_{(0)}B_{j,p}
&=
E_s\otimes J([G_i(m),G_j(p)])\\
&\quad+(1-k)p_im_jF_m(s),
\end{aligned}
\]
and
\[
(B_{i,m})_{(1)}B_{j,p}
=
(1-k)p_im_jE_s.
\]

The lattice vertex algebra identities give
\[
(H_{i,m})_{(0)}H_{j,p}
=
p_iH_{j,s}-m_jH_{i,s}-p_im_jF_m(s)
\]
and
\[
(H_{i,m})_{(1)}H_{j,p}
=
-p_im_jE_s.
\]
Since
\[
G_i(s)=G_i(m)+G_i(p),
\]
the noncentral terms combine to
\[
p_iD_{j,s}-m_jD_{i,s}.
\]
The central coefficients combine as
\[
-1+(1-k)=-k.
\]
Consequently,
\[
(D_{i,m})_{(0)}D_{j,p}
=
p_iD_{j,s}-m_jD_{i,s}-p_im_jU_m(s),
\]
and
\[
(D_{i,m})_{(1)}D_{j,p}
=
-kp_im_jE_s
=
-rp_im_jC_{0,s}.
\]
This proves the last row of the table. The remaining
rows follow from the affine current products and the
Heisenberg pairings.

We first check that the central assignments respect
the differential relation. Since
\[
Y(F_m(m),z)
=
\partial_zY(E_m,z),
\]
we have
\[
(F_m(m))_{(m_0)}
=
-m_0(E_m)_{(m_0-1)}.
\]
Therefore
\[
\begin{aligned}
&rm_0(C_{0,m})_{(m_0-1)}
+\sum_{j=1}^n m_j(C_{j,m})_{(m_0)}\\
&\qquad=
k\left[
m_0(E_m)_{(m_0-1)}
+(F_m(m))_{(m_0)}
\right]
=0.
\end{aligned}
\]
Thus \(\varphi\) respects
\[
\left(rm_0K_0+\sum_{j=1}^n m_jK_j\right)
\otimes t_0^{rm_0}t^m=0.
\]

Using the table, the twisted commutator formula reduces to
\[
[A_{(\mu)},B_{(\gamma)}]
=
(A_{(0)}B)_{(\mu+\gamma)}
+\mu(A_{(1)}B)_{(\mu+\gamma-1)}.
\]

For the current--current bracket, put
\[
q=\frac{m_0+p_0}{r}.
\]
Then
\[
\begin{aligned}
&[(X_{a,m})_{(m_0/r)},(X_{b,p})_{(p_0/r)}]\\
&\quad=
(X_{[a,b],s})_{(q)}
+(a|b)(U_m(s))_{(q)}\\
&\qquad+
m_0(a|b)(C_{0,s})_{(q-1)}.
\end{aligned}
\]
The central part is exactly
\[
(a|b)\,
\varphi\left(
\left(m_0K_0+\sum_{\ell=1}^n m_\ell K_\ell\right)
\otimes t_0^{m_0+p_0}t^s
\right).
\]
When \((a|b)\neq0\), the eigenspace condition implies
\(m_0+p_0\in r\mathbb Z\), so the central assignments
are applicable. When \((a|b)=0\), these central terms
are absent.

For the derivation--current bracket,
\[
\begin{aligned}
&[\varphi(d_i\otimes t_0^{rm_0}t^m),
  \varphi(a\otimes t_0^{p_0}t^p)]\\
&\quad=
[(D_{i,m})_{(m_0)},(X_{a,p})_{(p_0/r)}]\\
&\quad=
p_i(X_{a,s})_{(m_0+p_0/r)}\\
&\quad=
p_i\varphi(a\otimes t_0^{rm_0+p_0}t^s).
\end{aligned}
\]

Now put \(q_0=m_0+p_0\) and define
\[
Z=
\varphi\left(
\left(rm_0K_0+\sum_{j=1}^n m_jK_j\right)
\otimes t_0^{rq_0}t^s
\right).
\]
Thus
\[
Z=
rm_0(C_{0,s})_{(q_0-1)}
+(U_m(s))_{(q_0)}.
\]

For \(K_0\), we have
\[
\begin{aligned}
&[\varphi(d_i\otimes t_0^{rm_0}t^m),
  \varphi(K_0\otimes t_0^{rp_0}t^p)]\\
&\quad=
[(D_{i,m})_{(m_0)},(C_{0,p})_{(p_0-1)}]\\
&\quad=
p_i(C_{0,s})_{(q_0-1)}\\
&\quad=
p_i\varphi(K_0\otimes t_0^{rq_0}t^s).
\end{aligned}
\]

For \(1\leq i,j\leq n\),
\[
\begin{aligned}
&[\varphi(d_j\otimes t_0^{rm_0}t^m),
  \varphi(K_i\otimes t_0^{rp_0}t^p)]\\
&\quad=
[(D_{j,m})_{(m_0)},(C_{i,p})_{(p_0)}]\\
&\quad=
p_j(C_{i,s})_{(q_0)}
+\delta_{ij}(U_m(s))_{(q_0)}\\
&\qquad+
rm_0\delta_{ij}(C_{0,s})_{(q_0-1)}\\
&\quad=
p_j\varphi(K_i\otimes t_0^{rq_0}t^s)
+\delta_{ij}Z.
\end{aligned}
\]

For the derivation--derivation bracket,
\[
\begin{aligned}
&[\varphi(d_i\otimes t_0^{rm_0}t^m),
  \varphi(d_j\otimes t_0^{rp_0}t^p)]\\
&\quad=
[(D_{i,m})_{(m_0)},(D_{j,p})_{(p_0)}]\\
&\quad=
p_i(D_{j,s})_{(q_0)}
-m_j(D_{i,s})_{(q_0)}\\
&\qquad-
p_im_j\left[
(U_m(s))_{(q_0)}
+rm_0(C_{0,s})_{(q_0-1)}
\right]\\
&\quad=
p_i\varphi(d_j\otimes t_0^{rq_0}t^s)
-m_j\varphi(d_i\otimes t_0^{rq_0}t^s)
-p_im_jZ.
\end{aligned}
\]
This is precisely the required bracket with cocycle
\(\phi_1\). The current--central and central--central
brackets vanish by the corresponding vertex products.

It remains to check the brackets involving \(d_0\).
Set
\[
G=
-\frac1r d_0^V\otimes I\otimes I
+I\otimes L_0^{\mathbb{L}_{\Gamma}}\otimes I
+I\otimes I\otimes N_J.
\]
Then \(\varphi(d_0)=-rG\).
The degree relations on the three factors imply
\[
[G,A(z)]=(z\partial_z+h)A(z),
\]
where
\[
h=1
\quad\text{for }A=X_{a,m},C_{i,m},D_{i,m},
\qquad
h=0
\quad\text{for }A=C_{0,m}.
\]
Hence
\[
[G,A_{(u)}]=(h-u-1)A_{(u)}.
\]
It follows that
\[
[\varphi(d_0),(X_{a,m})_{(m_0/r)}]
=
m_0(X_{a,m})_{(m_0/r)},
\]
\[
[\varphi(d_0),(C_{0,m})_{(m_0-1)}]
=
rm_0(C_{0,m})_{(m_0-1)},
\]
\[
[\varphi(d_0),(C_{i,m})_{(m_0)}]
=
rm_0(C_{i,m})_{(m_0)},
\]
and
\[
[\varphi(d_0),(D_{i,m})_{(m_0)}]
=
rm_0(D_{i,m})_{(m_0)}.
\].
This completes the proof of  \(\mathcal F_k(V,W)\) is a
\(\mathcal T(\sigma)\)-module.

Fix a weight \(\mu\). Since \(k\neq0\), the prescribed eigenvalues
of \(K_i,d_i\), \(1\leq i\leq n\), determine the lattice exponent
\(\beta\in\Gamma\) uniquely. Thus the \(\mu\)-weight space is
\[
\bigoplus_{a,b\geq0}
V_{\mu|_{\mathfrak h_0},\,\xi_{a,b}}
\otimes e^\beta\otimes
S(\hat{\mathfrak a}_{-})[a]\otimes
\mathcal A_{1-k,0}(W)[b],
\qquad
\xi_{a,b}
=\mu(d_0)+\frac r2(\beta,\beta)+r(a+b),
\]
where \(V_{\lambda,\xi}\) denotes the simultaneous
\(\mathfrak h_0\)-weight space of weight \(\lambda\) and
\(d_0^V\)-eigenspace of eigenvalue \(\xi\).
A nonzero summand satisfies
\[
r(a+b)\leq B-
\operatorname{Re}\!\left(\mu(d_0)+\frac r2(\beta,\beta)\right).
\]
Hence only finitely many pairs \((a,b)\) occur. Each summand is
finite-dimensional, since \(V\) has finite-dimensional weight
spaces and both graded factors have finite-dimensional
homogeneous components.
\end{proof}
Now let us consider the case \(V=L(\Lambda)\), the
highest-weight integrable irreducible module of the
twisted affine Lie algebra
\(\widehat{\mathfrak g}(\sigma)\) of level \(k\), where
\[
\Lambda(rK_0)=k\in\mathbb Z_{>0}.
\]

Set
\[
\begin{aligned}
F_k(L(\Lambda),W)
&=
L(\Lambda)\otimes\mathbb C[\Gamma]
\otimes S(\widehat{\mathfrak a}_{-})\\
&\qquad\otimes\mathcal A_{1-k,0}(W).
\end{aligned}
\]
For \(\gamma\in\Gamma\), define
\[
\begin{aligned}
F_k(L(\Lambda),W)(\gamma)
&=
L(\Lambda)\otimes\mathbb C[\gamma+Q]
\otimes S(\widehat{\mathfrak a}_{-})\\
&\qquad\otimes\mathcal A_{1-k,0}(W).
\end{aligned}
\]
The defining operators preserve these coset components.
Hence
\[
F_k(L(\Lambda),W)
=
\bigoplus_{\bar\gamma\in\Gamma/Q}
F_k(L(\Lambda),W)(\gamma),
\]
where one representative \(\gamma\) is chosen for each
coset.

\begin{theorem}\label{MT2}
For every \(\gamma\in\Gamma\), 
\(\mathcal T(\sigma)\)-module
\(F_k(L(\Lambda),W)(\gamma)\) is an integrable irreducible \(\mathcal T(\sigma)\)-module with finite dimensional weight spaces.
\end{theorem}

\begin{proof}
The integrability argument of \(F_k(L(\Lambda),W)(\gamma)\) is similar to that of proof of Theorem \ref{MT3}.
Let \(Z\) be any nonzero submodule of
\(F_k(L(\Lambda),W)(\gamma)\).
Reordering the tensor factors, we write
\[
F_k(L(\Lambda),W)(\gamma)=F_\gamma\otimes G,
\]
where
\[
F_\gamma=
\mathbb C[\gamma+Q]\otimes
S(\widehat{\mathfrak a}_{-}),
\qquad
G=L(\Lambda)\otimes\mathcal A_{1-k,0}(W).
\]

For \(1\leq i\leq n\) and \(a\in\mathbb Z\), we have
\[
\varphi(K_i\otimes t_0^{ra})
=
k\,\delta_i(a),
\qquad
\varphi(d_i\otimes t_0^{ra})
=
d_i(a),
\]
with identity operators on the remaining factors.
Since \(k\neq0\), all Heisenberg modes
\(\delta_i(a)\) and \(d_i(a)\) preserve \(Z\).

For \(a>0\), these modes act as scalar multiples of
partial derivatives on the oscillator variables;
for \(a<0\), they act as multiplication operators.
The zero modes \(d_i(0)\) separate the lattice
exponents, since
\[
d_i(0)e^{\gamma+q\delta}
=
\bigl((d_i,\gamma)+q_i\bigr)e^{\gamma+q\delta}.
\]
Consequently, from any finite sum
\[
\sum_{\beta,b}
(e^\beta\otimes x^b)\otimes g_{\beta,b}\in Z
\]
we can extract each coefficient in the form
\[
(e^\beta\otimes1)\otimes g_{\beta,b}\in Z.
\]
Indeed, polynomials in the zero modes first isolate
\(\beta\), and the oscillator multiplication and
differentiation operators then extract the polynomial
coefficients.

Furthermore,
\[
Y(e^{m\delta},z)=\frac{r}{k}C_{0,m}(z),
\]
so all modes of \(Y(e^{m\delta},z)\) preserve \(Z\).
On an oscillator-free vector,
\[
\begin{aligned}
Y(e^{m\delta},z)e^\beta
&=
\varepsilon(m\delta,\beta)
z^{(m\delta,\beta)}\\
&\quad\cdot
\left(e^{\beta+m\delta}\otimes1+O(z)\right),
\end{aligned}
\]
where \(\varepsilon(m\delta,\beta)\neq0\).
Its leading coefficient therefore shifts
\(e^\beta\) to \(e^{\beta+m\delta}\).
Using these shifts and the negative Heisenberg modes,
we obtain
\[
Z=F_\gamma\otimes G_Z,
\]
where
\[
G_Z=
\left\{
g\in G:
(e^\gamma\otimes1)\otimes g\in Z
\right\}.
\]
In particular, \(G_Z\neq0\).

We will be done if we show that \(G_Z=G\).

First, the operators
\[
\varphi(a\otimes t_0^{p_0})
=
a_{(p_0/r)}\otimes I
\]
act only on \(L(\Lambda)\). Hence
\[
(a_{(p_0/r)}\otimes I)G_Z\subseteq G_Z
\]
for every admissible \(a,p_0\).

We next recover the auxiliary currents.
For \(m\in\mathbb Z^n\), put
\[
E_m(z)=Y(e^{m\delta},z).
\]
By normal ordering, the coefficients of
\[
B_{i,m}(z)=:d_i(z)E_m(z):
\]
preserve \(Z\), because the modes of \(d_i(z)\) and
\(E_m(z)\) preserve \(Z\).
These normally ordered coefficients are locally finite
sums on each vector.

For \(m=e_j\), where \(e_j\) is the \(j\)-th standard
basis vector of \(\mathbb Z^n\), we have
\[
D_{i,e_j}(z)-B_{i,e_j}(z)
=
E_{e_j}(z)\otimes J_{ji}(z).
\]
Since \(Q\) is isotropic and its cocycle is normalized
trivially on \(Q\times Q\),
\[
:E_{-e_j}(z)E_{e_j}(z):=I.
\]
Therefore
\[
\begin{aligned}
&:E_{-e_j}(z)
\bigl(D_{i,e_j}(z)-B_{i,e_j}(z)\bigr):\\
&\qquad=I\otimes J_{ji}(z).
\end{aligned}
\]
Its coefficients preserve \(Z\). It follows that
\[
(I\otimes J_{ji}(a))G_Z\subseteq G_Z
\]
for all \(1\leq i,j\leq n\) and \(a\in\mathbb Z\).

It remains to show that these invariance properties
force \(G_Z=G\). Define the affine grading operator
\[
N_{L(\Lambda)}=\frac{\Lambda(d_0)I-d_0^{L(\Lambda)}}{r},
\]
so that
\[
N_{L(\Lambda)}v_\Lambda=0,
\qquad
[N_{L(\Lambda)},a_{(u)}]=-u\,a_{(u)}.
\]
Set
\[
N= N_{L(\Lambda)}\otimes I+I\otimes N_J.
\]
The eigenvalues of \(N\) belong to
\(\frac1r\mathbb Z_{\geq0}\), and each eigenspace
\(G[d]\) is finite-dimensional.

For \(g\in G_Z\), the formula for \(\varphi(d_0)\)
gives
\[
\begin{aligned}
&\varphi(d_0)
\bigl((e^\gamma\otimes1)\otimes g\bigr)\\
&\quad=
(e^\gamma\otimes1)\otimes
\left[
\left(\Lambda(d_0)-\frac r2(\gamma,\gamma)\right)g
-rNg
\right].
\end{aligned}
\]
Thus \(NG_Z\subseteq G_Z\).
Since \(N\) is diagonalizable, polynomial projections
onto the finitely many degrees occurring in any vector
show that
\[
G_Z=\bigoplus_d G_Z[d],
\qquad
G_Z[d]=G_Z\cap G[d].
\]

Let
\[
d=\min\{e:G_Z[e]\neq0\}.
\]
Every strictly positive affine mode lowers the
\(N\)-degree, and every positive auxiliary current mode
also lowers the \(N\)-degree. Hence
\[
(a_{(u)}\otimes I)G_Z[d]=0
\qquad(u>0),
\]
and
\[
(I\otimes J_A(a))G_Z[d]=0
\qquad(a>0).
\]

The finite-dimensional space \(G_Z[d]\) is invariant
under the zero-mode action of \(\mathfrak g_0\).
Since \(L(\Lambda)\) is integrable, this
\(\mathfrak g_0\)-action is integrable. We may therefore
choose
\[
0\neq g\in G_Z[d]
\]
such that
\[
(\mathfrak n_0^+\otimes I)g=0.
\]
Together with the vanishing of the strictly positive
affine modes, this gives
\[
(\widehat{\mathfrak g}(\sigma)^+\otimes I)g=0.
\]
Also,
\[
(I\otimes\mathfrak{gl}_n[u]_{>0})g=0.
\]

Now
\[
L(\Lambda)^{\widehat{\mathfrak g}(\sigma)^+}
=
\mathbb Cv_\Lambda,
\]
and
\[
\mathcal A_{1-k,0}(W)^{
\mathfrak{gl}_n[u]_{>0}}
=
W.
\]
For the latter equality, a homogeneous positive-degree
vector annihilated by all positive currents would
generate a proper graded submodule, contrary to the
irreducibility of \(\mathcal A_{1-k,0}(W)\).
Thus
\[
0\neq g\in\mathbb Cv_\Lambda\otimes W.
\]
In particular,
\[
v_\Lambda\otimes w\in G_Z
\]
for some \(0\neq w\in W\).

The auxiliary zero modes act on \(W\) as
\(\mathfrak{gl}_n\). Since \(W\) is irreducible,
\[
\mathbb Cv_\Lambda\otimes W\subseteq G_Z.
\]
Finally, \(L(\Lambda)\) is generated by \(v_\Lambda\)
under the affine algebra, and
\(\mathcal A_{1-k,0}(W)\) is generated by \(W\) under
the negative auxiliary currents. The already established
invariance of \(G_Z\) therefore implies
\[
G_Z
=
L(\Lambda)\otimes\mathcal A_{1-k,0}(W)
=
G.
\]
Consequently,
\[
Z=F_\gamma\otimes G
=F_k(L(\Lambda),W)(\gamma).
\]
This proves irreducibility.
\end{proof}
For \(\gamma\in\Gamma\), put
\[
c_i=(\gamma,\delta_i),\qquad
u_i=(\gamma,d_i),\qquad
N=(\gamma,m\delta).
\]
For \(k\neq0\), define
\(\widetilde{F_\gamma}\in
\operatorname{Aut}\mathcal T(\sigma)\) by
\[
\begin{aligned}
\widetilde{F_\gamma}
(x\otimes t_0^{rm_0+j}t^m)
&=x\otimes t_0^{rm_0+j+rN}t^m,\\
\widetilde{F_\gamma}
(K_0\otimes t_0^{rm_0}t^m)
&=K_0\otimes t_0^{r(m_0+N)}t^m,\\
\widetilde{F_\gamma}
(K_i\otimes t_0^{rm_0}t^m)
&=(K_i+rc_iK_0)\otimes t_0^{r(m_0+N)}t^m,\\
\widetilde{F_\gamma}
(d_i\otimes t_0^{rm_0}t^m)
&=\left(d_i+\frac{ru_i}{k}K_0\right)
  \otimes t_0^{r(m_0+N)}t^m,\\
\widetilde{F_\gamma}(d_0)
&=d_0-r\sum_{i=1}^{n}c_i d_i
-\frac{r^2}{2k}(\gamma,\gamma)K_0,
\end{aligned}
\qquad 1\leq i\leq n.
\]
This automorphism extends \(F_\gamma\).

\begin{theorem}
Let \(W\) be a finite-dimensional irreducible
\(\mathfrak{gl}_n\)-module.
\begin{enumerate}
\item[(i)]
For every \(\gamma\in\Gamma\),
\[
F_k(L(\Lambda),W)(\gamma)
\cong
F_k(L(\Lambda),W)(0)^{\,\widetilde{F_\gamma}}
\]
as \(\mathcal T(\sigma)\)-modules.

 \item[(ii)] The module \( F_k(L(\Lambda),W)(0)\) is a generalized highest weight irreducible \(\mathcal{T}(\sigma)\) module with finite dimensional weight spaces.

\item[(iii)]
If \(V\) is an integrable
\(\hat{\mathfrak g}(\sigma)\)-module of positive level \(k\)
in category \(\mathcal O\), then \(F_k(V,W)\) is a
completely reducible integrable \(\mathcal T(\sigma)\)-module
with finite-dimensional weight spaces.
\end{enumerate}
\end{theorem}
\begin{proof}
(i) follows by  calculations similar to those in the proof of Theorem \ref{MT3}. 

(ii)Set
\[
v(q,w)=v_\Lambda\otimes e^{q\delta}\otimes1\otimes w,
\qquad
T_0=\mathbb Cv_\Lambda\otimes\mathbb C[Q]\otimes1\otimes W.
\]
In addition to the actions already checked for
\(\tau(\sigma)\), we have
\[
(d_i\otimes t^m)v(q,w)
=
v\left(q+m,\,
q_iw+\sum_{j=1}^{n}m_j\psi(E_{ji})w\right).
\]
Thus \(T_0\) is a \(\mathcal T(\sigma)^0\)-module.

Let \(Z\subseteq T_0\) be a nonzero
\(\mathcal T(\sigma)^0\)-submodule. The operators \(d_i\)
separate the lattice exponents, while
\[
(K_0\otimes t^m)v(q,w)=\frac{k}{r}v(q+m,w).
\]
Hence
\[
Z=\bigoplus_{q\in\mathbb Z^n}v(q,W_Z)
\]
for some nonzero subspace \(W_Z\subseteq W\).
Taking \(m=e_j\) in the spatial-derivation action and
subtracting \(q_i v(q+e_j,w)\), we obtain
\[
\psi(E_{ji})W_Z\subseteq W_Z.
\]
Since \(W\) is irreducible, \(W_Z=W\). Therefore \(T_0\)
is irreducible under \(\mathcal T(\sigma)^0\).

The current and central elements of
\(\mathcal T(\sigma)^+\) annihilate \(T_0\), as in the proof
for \(M(0)\). For the remaining positive elements, note that
\[
D_{i,m}(z)v(q,w)
\in z^{-1}F_k(L(\Lambda),W)(0)[[z]],
\]
because the positive Heisenberg modes annihilate
\(e^{q\delta}\otimes1\), and \(J_{ji}(s)W=0\) for \(s>0\).
Consequently,
\[
(D_{i,m})_{(s)}v(q,w)=0
\qquad(s>0),
\]
and hence \(\mathcal T(\sigma)^+T_0=0\).

Finally, put
\[
Z=U(\mathcal T(\sigma))T_0.
\]
The generation argument for \(M(0)\) gives the affine factor,
all lattice exponents, and the negative \(\delta_i\)-modes.
Since
\[
D_{i,0}(z)=d_i(z),
\]
the negative \(d_i\)-modes also preserve \(Z\), giving the
whole factor \(S(\hat{\mathfrak a}_{-})\).

It remains to generate the auxiliary factor. Write
\(E_m(z)=Y(e^{m\delta},z)\). The identity
\[
D_{i,e_j}(z)-:d_i(z)E_{e_j}(z):
=
E_{e_j}(z)J_{ji}(z)
\]
and isotropy give
\[
:E_{-e_j}(z)
\bigl(D_{i,e_j}(z)-:d_i(z)E_{e_j}(z):\bigr):
=
J_{ji}(z).
\]
All modes on the left preserve \(Z\); the normally ordered
sums are locally finite on each vector. Thus every
\(J_{ji}(s)\) preserves \(Z\).
Since \(\mathcal A_{1-k,0}(W)\) is generated by \(W\)
under negative auxiliary modes, we conclude that
\[
U(\mathcal T(\sigma))T_0=F_k(L(\Lambda),W)(0).
\]

(iii) is now evident from (i) and (ii).
\end{proof}
Now, we recall the positive-central-charge result in
\cite{FJS}, using the normalization and the extension
of its highest-space argument established above.

\subsection{Revisiting the results in  \cite{JiangMeng} and \cite{FJS}}
Let \(\mathcal V\) be an irreducible integrable
\(\mathcal T(\sigma)\)-module with finite-dimensional
weight spaces such that
\[
K_0|_{\mathcal V}=\frac{c_0}{r}I,
\qquad
K_i|_{\mathcal V}=0\quad(1\leq i\leq n),
\qquad
c_0\in\mathbb Z_{>0}.
\]
Thus \(c_0\) is the canonical twisted affine level,
whereas \(c_0/r\) is the eigenvalue of the inherited
central element \(K_0\).

Then
\[
T_{\mathcal V}
:=
\mathcal V^{\mathcal T(\sigma)^+}
\neq0
\]
is an irreducible \(\mathcal T(\sigma)^0\)-module.

Further, there exist a dominant integral twisted
affine highest weight \(\Lambda\), with
\[
\Lambda(rK_0)=c_0,
\qquad
\Lambda(K_0)=\frac{c_0}{r},
\]
a finite-dimensional irreducible
\(\mathfrak{gl}_n\)-module \(W\), with action \(\psi\),
and parameters
\[
\alpha\in\mathbb C^n,\qquad \eta\in\mathbb C,
\]
such that
\[
T_{\mathcal V}
\cong
W\otimes
\mathbb C[t_1^{\pm1},\ldots,t_n^{\pm1}].
\]
Writing \(w[q]=w\otimes t^q\), its action is
\[
(h\otimes t^m)w[q]
=
\Lambda(h)w[q+m],
\qquad h\in\mathfrak h_0,
\]
\[
(K_0\otimes t^m)w[q]
=
\frac{c_0}{r}w[q+m],
\]
\[
(K_i\otimes t^m)w[q]=0,
\qquad 1\leq i\leq n,
\]
\[
(d_i\otimes t^m)w[q]
=
\left(
(q_i+\alpha_i)w
+\sum_{j=1}^n m_j\psi(E_{ji})w
\right)[q+m],
\]
and
\[
d_0w[q]=\eta w[q].
\]
We choose \(\Lambda(d_0)=\eta\).

Moreover, \(\mathcal V\) is determined up to
isomorphism by \(T_{\mathcal V}\): it is the unique
irreducible quotient of
\[
\operatorname{Ind}(T_{\mathcal V})
=
U(\mathcal T(\sigma))
\otimes_{U(\mathcal T(\sigma)^0
                   \oplus\mathcal T(\sigma)^+)}
T_{\mathcal V},
\]
where
\[
\mathcal T(\sigma)^+T_{\mathcal V}=0.
\]

Now, using our construction, we realize this
irreducible quotient explicitly.

Let
\[
\gamma_\alpha=\sum_{i=1}^n\alpha_i\delta_i,
\qquad
F_\alpha
=
\mathbb C[\gamma_\alpha+Q]
\otimes S(\widehat{\mathfrak a}_{-}).
\]
Here \(\mathbb C[\gamma_\alpha+Q]\) denotes the
space with formal basis
\[
\{e^{\gamma_\alpha+q\delta}:q\in\mathbb Z^n\};
\]
we do not require \(\gamma_\alpha\in\Gamma\).
Since
\[
(m\delta,\gamma_\alpha)=0
\qquad(m\in\mathbb Z^n),
\]
the lattice fields used in our construction act on
\(F_\alpha\) by the same formulas.

Consider the space
\[
M_{c_0}(\alpha)
=
L(\Lambda)\otimes F_\alpha
\otimes\mathcal A_{1-c_0,0}(W).
\]

Define the fields
\[
X_{a,m}(z)
=
Y^{L(\Lambda)}(a,z)
\otimes Y(e^{m\delta},z)\otimes I,
\]
\[
C_{0,m}(z)
=
\frac{c_0}{r}
I\otimes Y(e^{m\delta},z)\otimes I,
\]
\[
C_{i,m}(z)
=
c_0 I\otimes
Y(\delta_i(-1)e^{m\delta},z)\otimes I,
\]
and
\[
\begin{aligned}
D_{i,m}(z)
&=
I\otimes Y(d_i(-1)e^{m\delta},z)\otimes I\\
&\quad+
\sum_{j=1}^n m_j
I\otimes Y(e^{m\delta},z)\otimes J_{ji}(z).
\end{aligned}
\]
The \(\mathcal T(\sigma)\)-action is given by
\[
\varphi(a\otimes t_0^{m_0}t^m)
=
(X_{a,m})_{(m_0/r)},
\]
\[
\varphi(K_0\otimes t_0^{rm_0}t^m)
=
(C_{0,m})_{(m_0-1)},
\]
\[
\varphi(K_i\otimes t_0^{rm_0}t^m)
=
(C_{i,m})_{(m_0)},
\qquad 1\leq i\leq n,
\]
\[
\varphi(d_i\otimes t_0^{rm_0}t^m)
=
(D_{i,m})_{(m_0)},
\qquad 1\leq i\leq n,
\]
and
\[
\begin{aligned}
\varphi(d_0)
&=
d_0^{L(\Lambda)}\otimes I\otimes I\\
&\quad-rI\otimes L_0^{\mathbb L_\Gamma}\otimes I
-rI\otimes I\otimes N_J,
\end{aligned}
\]
where
\[
d_0^{L(\Lambda)}v_\Lambda=\eta v_\Lambda.
\]
In the current assignment, \(a\) belongs to the
eigenspace compatible with \(m_0\).

By the module construction already proved,
\(M_{c_0}(\alpha)\) is a
\(\mathcal T(\sigma)\)-module.
The proof of Theorem~\ref{MT2} applies equally to
the formal isotropic shift \(F_\alpha\):
the Heisenberg zero modes separate its lattice
exponents, the exponential fields shift these
exponents by \(Q\), and the auxiliary currents
are recovered in the same way.
Therefore \(M_{c_0}(\alpha)\) is irreducible.

Further,
\[
\begin{aligned}
T_{M_{c_0}(\alpha)}
&:=
M_{c_0}(\alpha)^{\mathcal T(\sigma)^+}\\
&=
\mathbb Cv_\Lambda
\otimes\mathbb C[\gamma_\alpha+Q]
\otimes1\otimes W.
\end{aligned}
\]
Indeed, annihilation by the positive affine
currents forces the first factor into
\(\mathbb Cv_\Lambda\).
The positive Heisenberg modes remove all lattice
oscillators. Projecting the remaining positive
derivation equations onto the oscillator-free
space then forces the auxiliary factor into
\[
\mathcal A_{1-c_0,0}(W)^{
\mathfrak{gl}_n[u]_{>0}}=W.
\]
The reverse inclusion follows directly from the
highest-vector conditions and the field expansions.

Let us denote
\[
v(q,w)
=
v_\Lambda\otimes
e^{\gamma_\alpha+q\delta}\otimes1\otimes w.
\]
Extracting the degree-zero modes of the defining
fields gives the following
\(\mathcal T(\sigma)^0\)-action:
\[
(h\otimes t^m)v(q,w)
=
\Lambda(h)v(q+m,w),
\]
\[
(K_0\otimes t^m)v(q,w)
=
\frac{c_0}{r}v(q+m,w),
\]
\[
(K_i\otimes t^m)v(q,w)=0,
\qquad 1\leq i\leq n,
\]
\[
\begin{aligned}
(d_i\otimes t^m)v(q,w)
=
v\left(
q+m,\,
(q_i+\alpha_i)w+
\sum_{j=1}^n m_j\psi(E_{ji})w
\right),
\end{aligned}
\]
and
\[
d_0v(q,w)=\eta v(q,w).
\]

Consequently, the map
\[
w[q]\longmapsto v(q,w)
\]
gives an isomorphism of
\(\mathcal T(\sigma)^0\)-modules
\[
T_{\mathcal V}\cong T_{M_{c_0}(\alpha)}.
\]
In particular, \(T_{M_{c_0}(\alpha)}\) is irreducible
as a \(\mathcal T(\sigma)^0\)-module.

Since \(M_{c_0}(\alpha)\) is irreducible and contains
this nonzero highest space, it is generated by it.
The universal property of induction therefore gives
a surjective \(\mathcal T(\sigma)\)-module map
\[
\operatorname{Ind}(T_{\mathcal V})
\twoheadrightarrow M_{c_0}(\alpha).
\]
Both \(\mathcal V\) and \(M_{c_0}(\alpha)\) are the
unique irreducible highest-space quotient of
\(\operatorname{Ind}(T_{\mathcal V})\).
Consequently,
\[
{
\mathcal V
\cong
M_{c_0}(\alpha)
=
L(\Lambda)\otimes F_\alpha
\otimes\mathcal A_{1-c_0,0}(W).
}
\]
We have proved the following:
\begin{theorem}
Let \(\mathcal V\) be an irreducible integrable
\(\mathcal T(\sigma)\)-module with finite-dimensional
weight spaces such that
\[
K_0|_{\mathcal V}=\frac{k}{r}I,
\qquad
K_i|_{\mathcal V}=0\quad(1\leq i\leq n),
\qquad k\in\mathbb Z_{>0}.
\]
Then there exist a dominant integral twisted affine
highest weight \(\Lambda\), with
\(\Lambda(rK_0)=k\), a finite-dimensional irreducible
\(\mathfrak{gl}_n\)-module \(W\), and
\(\alpha\in\mathbb C^n\), such that
\[
\mathcal V
\cong
L(\Lambda)\otimes
\mathbb C[\gamma_\alpha+Q]
\otimes S(\widehat{\mathfrak a}_{-})
\otimes\mathcal A_{1-k,0}(W),
\qquad
\gamma_\alpha=\sum_{i=1}^n\alpha_i\delta_i.
\]
The action is given by the field assignments above,
with the \(d_0\)-action normalized to match that
of \(\mathcal V\).
\end{theorem}
\begin{remark}
In \cite{FJS}, the classification of modules on which
\(K_i\) acts trivially for \(1\leq i\leq n\) is stated
under the assumption that \(K_0\) acts as a positive integer.
In our normalisation, the canonical twisted affine central
element is \(K_\sigma=rK_0\). Thus the positive integral-level
condition is
\[
K_0|_V=c_0\operatorname{Id}_V,
\qquad rc_0\in\mathbb Z_{>0}.
\]
A verification of the relevant arguments shows that the
classification remains valid under this weaker assumption.
Consequently, it extends to
\(c_0\in\frac1r\mathbb Z_{>0}\), with the remaining
\(K_i\) acting trivially.
\end{remark}
\subsection{Extension of Vir action}
Now, consider the set of derivations
\[
\left\{
d(s):=-\frac1r t_0^{rs+1}\frac{d}{dt_0}
:s\in\mathbb Z
\right\}
\]
on the ring \(\mathbb C[t_0^{\pm1}]\).
Their brackets are
\[
[d(p),d(q)]=(p-q)d(p+q).
\]

We consider the following mixed brackets with the
generators of \(\mathcal T(\sigma)\):
\[
\begin{aligned}
&[d(p),x\otimes t_0^{rs+j}t^m]\\
&\qquad=
-\frac{rs+j}{r}
x\otimes t_0^{r(s+p)+j}t^m,
\qquad 0\leq j\leq r-1,
\end{aligned}
\]
where \(x\) belongs to the compatible
\(\sigma\)-eigenspace,
\[
[d(p),K_i\otimes t_0^{rs}t^m]
=
-sK_i\otimes t_0^{r(s+p)}t^m,
\qquad 1\leq i\leq n,
\]
\[
[d(p),K_0\otimes t_0^{rs}t^m]
=
-(s+p)K_0\otimes t_0^{r(s+p)}t^m,
\]
and
\[
\begin{aligned}
&[d(p),d_i\otimes t_0^{rs}t^m]\\
&\qquad=
-sd_i\otimes t_0^{r(s+p)}t^m
+r\binom{p+1}{2}
K_0\otimes t_0^{r(s+p)}t^m.
\end{aligned}
\]

Let \(\mathrm{Vir}\) be the Virasoro Lie algebra
with brackets
\[
[d(p),d(q)]
=
(p-q)d(p+q)
+\delta_{p+q,0}\frac{p^3-p}{12}c,
\]
where \(c\) is central. We consider the resulting
Lie algebra
\[
\mathcal T(\sigma)_{\mathrm{Vir}}
=
\mathcal T(\sigma)+\mathrm{Vir},
\]
with
\[
\mathcal T(\sigma)\cap\mathrm{Vir}
=
\mathbb Cd_0,
\qquad
d(0)=-\frac1r d_0.
\]
In particular,
\[
[d_0,d(p)]=rp\,d(p),
\qquad
[c,\mathcal T(\sigma)_{\mathrm{Vir}}]=0.
\]

Consider
\[
M(\alpha)
=
L(\Lambda)\otimes F_\alpha
\otimes\mathcal A_{1-k,0}(W),
\]
and assume
\[
1-k\neq0,
\qquad
1-k\neq-n\quad\text{if }n\geq2.
\]
Put \(\kappa=1-k\), and let
\[
H(z)=\sum_{i=1}^nJ_{ii}(z).
\]
The auxiliary current relations give
\[
H(z)H(w)\sim\frac{n\kappa I}{(z-w)^2},
\qquad
H(z)J_{ab}(w)
\sim\frac{\kappa\delta_{ab}I}{(z-w)^2}.
\]

Choose trace-dual bases \(\{u_a\}\) and
\(\{u^a\}\) of \(\mathfrak{sl}_n\). Define
\[
T_J(z)
=
\frac1{2(\kappa+n)}
\sum_a:J_{u_a}(z)J_{u^a}(z):
+\frac1{2n\kappa}:H(z)H(z):.
\]
For \(n=1\), all \(\mathfrak{sl}_n\)-summands in
the formulas below are omitted.

Let \(T_{\mathfrak g}(z)\) be the twisted affine
Sugawara field on \(L(\Lambda)\), and put
\[
T_{\mathrm{Hyp}}(z)
=
\sum_{i=1}^n:\delta_i(z)d_i(z):.
\]
Identity tensor factors are suppressed.
To get the desired brackets, we need a shift which was considered by Dong and Mason (see \cite{DongMason} Section 3, equation 3.2), also see 4.33 of \cite{YULYB}. Define
\[
\begin{aligned}
T(z)
&=
T_{\mathfrak g}(z)+T_{\mathrm{Hyp}}(z)+T_J(z)\\
&\quad+
\frac1{2\kappa}\partial_zH(z)
-\frac{k}{2}\sum_{i=1}^n\partial_z\delta_i(z),
\end{aligned}
\]
and write
\[
T(z)=\sum_{p\in\mathbb Z}L_pz^{-p-2}.
\]

Let
\[
L_0^{\mathfrak g}v_\Lambda
=
\Delta_\Lambda v_\Lambda,
\qquad
L_0^Jw=\Delta_Jw\quad(w\in W),
\qquad
H(0)|_W=bI_W.
\]
Here
\[
\Delta_J
=
\frac{\Omega_W}{2(\kappa+n)}
+\frac{b^2}{2n\kappa},
\]
where \(\Omega_W\) is the scalar by which the
trace-normalized quadratic Casimir of
\(\mathfrak{sl}_n\) acts on \(W\).

The following is the main result of this section.

\begin{theorem}
Suppose that the \(d_0\)-action on \(M(\alpha)\)
is normalized so that its eigenvalue on the highest
space is
\[
{
\eta
=
-r\left(
\Delta_\Lambda+\Delta_J-\frac{b}{2\kappa}
\right).
}
\]
Then the \(\mathcal T(\sigma)\)-module structure
on \(M(\alpha)\) extends to
\(\mathcal T(\sigma)_{\mathrm{Vir}}\) by
\[
d(p)\longmapsto L_p,
\qquad
c\longmapsto c_{\mathrm{tot}}I,
\]
where
\[
{
c_{\mathrm{tot}}
=
\frac{k\dim\mathfrak g}{k+h^\vee}
+2n
+\frac{\kappa(n^2-1)}{\kappa+n}
+1-\frac{3n}{\kappa}.
}
\]
For these operators, the displayed normalization
is necessary and sufficient for compatibility
with \(d(0)=-d_0/r\).
\end{theorem}

\begin{proof}
We first verify compatibility on the intersection
\(\mathcal T(\sigma)\cap\mathrm{Vir}\).

Put
\[
N_L=L_0^{\mathfrak g}-\Delta_\Lambda I.
\]
Since \(L_0^J-N_J\) commutes with all auxiliary
currents and acts on \(W\) as \(\Delta_J I\),
\[
L_0^J=N_J+\Delta_J I.
\]
Furthermore,
\[
H(0)=bI
\]
on the auxiliary module, and
\[
\delta_i(0)=0
\]
on \(F_\alpha\), since
\(\gamma_\alpha+Q\) is isotropic.

Consequently,
\[
\begin{aligned}
L_0
&=
N_L+L_0^{\mathbb L_\Gamma}+N_J\\
&\quad+
\left(
\Delta_\Lambda+\Delta_J-\frac{b}{2\kappa}
\right)I.
\end{aligned}
\]
On the other hand, the existing temporal
derivation acts as
\[
\varphi(d_0)
=
\eta I-rN_L
-rL_0^{\mathbb L_\Gamma}-rN_J.
\]
Thus
\[
\begin{aligned}
\varphi(d_0)+rL_0
=
\left[
\eta+
r\left(
\Delta_\Lambda+\Delta_J-\frac{b}{2\kappa}
\right)
\right]I.
\end{aligned}
\]
The assumed normalization therefore gives
\[
\varphi(d_0)=-rL_0.
\]
Hence the assignments agree on the common
one-dimensional subalgebra.

We next verify the remaining mixed brackets.
The current field satisfies
\[
T(z)X_{a,m}(w)
\sim
\frac{X_{a,m}(w)}{(z-w)^2}
+\frac{\partial_wX_{a,m}(w)}{z-w}.
\]
Therefore
\[
[L_p,(X_{a,m})_{(u)}]
=
-u(X_{a,m})_{(p+u)}.
\]
Taking \(u=(rs+j)/r\), we obtain
\[
\begin{aligned}
&[L_p,\varphi(x\otimes t_0^{rs+j}t^m)]\\
&\qquad=
-\frac{rs+j}{r}
\varphi(x\otimes t_0^{r(s+p)+j}t^m).
\end{aligned}
\]

Write \(E_m(w)=Y(e^{m\delta},w)\).
Since
\[
T(z)E_m(w)
\sim\frac{\partial_wE_m(w)}{z-w},
\]
we have
\[
[L_p,(e^{m\delta})_{(s-1)}]
=
-(s+p)(e^{m\delta})_{(s+p-1)}.
\]
Using
\[
\varphi(K_0\otimes t_0^{rs}t^m)
=
\frac{k}{r}(e^{m\delta})_{(s-1)},
\]
this gives
\[
\begin{aligned}
&[L_p,\varphi(K_0\otimes t_0^{rs}t^m)]\\
&\qquad=
-(s+p)\varphi(K_0\otimes t_0^{r(s+p)}t^m).
\end{aligned}
\]

Likewise,
\[
T(z)C_{i,m}(w)
\sim
\frac{C_{i,m}(w)}{(z-w)^2}
+\frac{\partial_wC_{i,m}(w)}{z-w},
\]
so
\[
[L_p,(C_{i,m})_{(s)}]
=
-s(C_{i,m})_{(p+s)}.
\]
Hence
\[
\begin{aligned}
&[L_p,\varphi(K_i\otimes t_0^{rs}t^m)]\\
&\qquad=
-s\varphi(K_i\otimes t_0^{r(s+p)}t^m).
\end{aligned}
\]

For the derivation field, the ordinary lattice
Sugawara term contributes \(m_iE_m(w)\) to the
third-order pole. The trace-current correction
contributes \(-m_iE_m(w)\), and the lattice
background correction contributes \(kE_m(w)\).
Thus
\[
T(z)D_{i,m}(w)
\sim
\frac{kE_m(w)}{(z-w)^3}
+\frac{D_{i,m}(w)}{(z-w)^2}
+\frac{\partial_wD_{i,m}(w)}{z-w}.
\]
Consequently,
\[
\begin{aligned}
[L_p,(D_{i,m})_{(s)}]
&=
-s(D_{i,m})_{(p+s)}\\
&\quad+
k\binom{p+1}{2}
(e^{m\delta})_{(p+s-1)}.
\end{aligned}
\]
Using
\[
k(e^{m\delta})_{(p+s-1)}
=
r\varphi(K_0\otimes t_0^{r(p+s)}t^m),
\]
we obtain
\[
\begin{aligned}
&[L_p,\varphi(d_i\otimes t_0^{rs}t^m)]\\
&\quad=
-s\varphi(d_i\otimes t_0^{r(s+p)}t^m)\\
&\qquad+
r\binom{p+1}{2}
\varphi(K_0\otimes t_0^{r(s+p)}t^m).
\end{aligned}
\]

Finally, we verify the Virasoro bracket.
Write
\[
L_p=L_p^0+(p+1)A(p),
\]
where
\[
L_p^0
=
L_p^{\mathfrak g}
+L_p^{\mathrm{Hyp}}+L_p^J,
\qquad
A(p)
=
-\frac1{2\kappa}H(p)
+\frac{k}{2}\sum_i\delta_i(p).
\]
The ordinary Sugawara operators have total
central charge
\[
c^0
=
\frac{k\dim\mathfrak g}{k+h^\vee}
+2n
+\frac{\kappa(n^2-1)}{\kappa+n}
+1.
\]
Moreover,
\[
[L_p^0,A(q)]=-qA(p+q),
\qquad
[A(p),A(q)]
=
\frac{n}{4\kappa}p\delta_{p+q,0}I.
\]
The mixed terms satisfy
\[
\begin{aligned}
&[L_p^0,(q+1)A(q)]
+[(p+1)A(p),L_q^0]\\
&\qquad=
(p-q)(p+q+1)A(p+q),
\end{aligned}
\]
whereas
\[
\begin{aligned}
&[(p+1)A(p),(q+1)A(q)]\\
&\qquad=
\frac{n}{4\kappa}
p(p+1)(q+1)\delta_{p+q,0}I\\
&\qquad=
-\frac{n}{4\kappa}
(p^3-p)\delta_{p+q,0}I.
\end{aligned}
\]
Therefore
\[
\begin{aligned}
[L_p,L_q]
&=
(p-q)L_{p+q}\\
&\quad+
\frac{c_{\mathrm{tot}}}{12}
(p^3-p)\delta_{p+q,0}I,
\end{aligned}
\]
where
\[
c_{\mathrm{tot}}=c^0-\frac{3n}{\kappa}.
\]
In particular,
\[
[\varphi(d_0),L_p]
=
[-rL_0,L_p]
=
rpL_p.
\]
All defining brackets and the identification
\(d(0)=-d_0/r\) are satisfied.
\end{proof}
 
\bibliographystyle{plain}
\bibliography{GVTTLAreference}

\end{document}